\pdfoutput=1
\documentclass[a4paper,11pt]{amsart}

\usepackage[margin=1in,includehead,includefoot]{geometry}
\usepackage[utf8]{inputenc}
\usepackage[T1]{fontenc}
\usepackage{lmodern,microtype}
\usepackage{mathtools,amssymb,amsthm,enumitem}
\usepackage{tikz}
\usepackage[unicode]{hyperref}
\usepackage{bookmark}

\definecolor{columnblue}{RGB}{36,101,139}
\definecolor{highlight}{RGB}{186,66,21}

\hypersetup{colorlinks=true,linkcolor=black,citecolor=black,filecolor=black,urlcolor=black}

\makeatletter
\def\@setthanks{\vspace{-\baselineskip}\def\thanks##1{\@par\noindent##1\@addpunct.}\thankses}
\def\@setaddresses{%
  \par\nobreak\begingroup\footnotesize\interlinepenalty\@M\bigskip
  \def\author##1{}%
  \def\address##1##2{%
    \par\nobreak\addvspace\medskipamount\noindent
    \@ifnotempty{##1}{\textit{##1}: }{\ignorespaces##2}%
  }%
  \def\email##1##2{\ifvmode\else\unskip; \fi\textit{email}: ##2}%
  \addresses\par
  \endgroup
}
\g@addto@macro\@adjustvertspacing{\belowdisplayshortskip\belowdisplayskip}
\makeatother

\setlist[enumerate,1]{label=\upshape{(\arabic*)}, leftmargin=2.3em}
\setlist[enumerate,2]{label=\upshape{(\alph*)}, leftmargin=*, widest=a}
\setlist[itemize]{label=\upshape{\textbullet}, labelindent=1.5em, leftmargin=2.3em}

\newtheorem{theorem}{Theorem}
\newtheorem{corollary}[theorem]{Corollary}
\newtheorem{lemma}[theorem]{Lemma}
\newtheorem{claim}{Claim}[theorem]

\renewcommand{\qedsymbol}{$\square$}

\def\calG{\mathcal{G}}

\def\setN{\mathbb{N}}
\def\setR{\mathbb{R}}

\newcommand\radchi[1]{\zeta^{#1}}

\DeclarePairedDelimiter\set{\{}{\}}

\DeclarePairedDelimiter\size{\lvert}{\rvert}

\let\leq\leqslant
\let\geq\geqslant
\let\setminus\smallsetminus

\hypersetup{
  pdftitle={On the coarse Hadwiger conjecture and Scott's conjecture},
  pdfauthor={Bartosz Walczak},
}

\title{On the coarse Hadwiger conjecture and Scott's~conjecture}

\author{Bartosz Walczak}
\thanks{The author was partially supported by the National Science Center, Poland, under grant 2019/34/E/ST6/00443.}
\address{Department of Theoretical Computer Science, Faculty of Mathematics and Computer Science, Jagiellonian University, Kraków, Poland}
\email{\href{mailto:bartosz.walczak@uj.edu.pl}{bartosz.walczak@uj.edu.pl}}

\begin{document}

\begin{abstract}
We present proofs of the following two results, which were provided to the author by ChatGPT-6.3 Astra.

1. For every graph $H$, there is a constant $c_H$ such that for every $d$, the class of graphs that exclude $H$ as a $d$-fat minor has Assouad--Nagata dimension at most $c_H$.
This proves the non-uniform version of the coarse Hadwiger conjecture.
In a follow-up paper, we will present the proof of the absolute bound of $2$ using a dimension reduction argument, which was also found by ChatGPT-6.3 Astra.

2. For every graph $H$, there are a positive integer $\rho$ and a function $f$ with the following property.
Every graph $G$ of clique number $\omega$ that excludes induced subdivisions of $H$ admits a vertex coloring with at most $f(\omega)$ colors in which every monochromatic component is contained in a ball of radius $\rho$ in $G$.
This is a relaxation of Scott's conjecture, which asked whether one could take $\rho=0$.
Together with known results, this implies that the class of graphs excluding induced subdivisions of $H$ is Burling-controlled, that is, the chromatic number of a graph in the class is bounded in terms of its clique number and the maximum $k$ such that it contains the $k$th graph from Burling's construction as an induced subgraph.
\end{abstract}

\maketitle

\section{Introduction}
\label{sec:introduction}

What structure is forced in a graph if every coloring of its vertices with $k$ colors has a monochromatic connected component that cannot be covered by a single ball of radius $\rho$?

For a fixed graph $H$, we give two answers to this question.
First, we can force $H$ as a $d$-fat minor for any prescribed positive integer $d$.
Here $k$ depends only on $H$, while $\rho$ depends on $H$ and $d$.
Second, if we assume a bound on the clique number, we can force an induced subdivision of $H$.
In this case, $\rho$ depends only on $H$, while $k$ depends on $H$ and the bound on the clique number.

The first result, applied to powers of graphs, yields a non-uniform version of the so-called coarse Hadwiger conjecture~\cite{bonamy-et-al,georgakopoulos-papasoglu}.
The second settles a conjecture of Scott and Seymour~\cite{scott-seymour-vi} relating the chromatic number of a graph to the chromatic numbers of its balls of bounded radius.
A common construction underlies both proofs.

All graphs considered in this paper are finite and simple.
Let $d_G(x,y)$ denote the distance between vertices $x$ and $y$ in a graph $G$, which we set to $\infty$ when $x$ and $y$ belong to different connected components of $G$.
For $X,Y\subseteq V(G)$, let $d_G(X,Y)=\min_{x\in X,\,y\in Y}d_G(x,y)$, where $\min\emptyset=\infty$.
We define the distances between a vertex and a set analogously.
Let $N_G^\rho[X]=\set{v\in V(G)\colon d_G(X,v)\leq\rho}$ and $N_G^\rho[x]=N_G^\rho[\set{x}]$.
We write $N_G[X]$ for $N_G^1[X]$.
For a positive integer $\delta$, the \emph{$\delta$th power} of $G$, denoted by $G^\delta$, is the graph with vertex set $V(G)$ in which two distinct vertices $x$ and $y$ are adjacent if and only if $d_G(x,y)\leq\delta$.

For a graph $G$, a set $X\subseteq V(G)$, and an integer $\rho\geq 0$, let $\radchi{\rho}_G(X)$ denote the minimum number of colors needed to color the vertices of $X$ so that every monochromatic component of $G[X]$ is contained in $N^\rho_G[v]$ for some vertex $v\in V(G)$ (not necessarily in $X$).
Let $\radchi{\rho}(G)=\radchi{\rho}_G(V(G))$.
In particular, $\radchi{0}(G)$ is $\chi(G)$, the chromatic number of $G$.
When the graph $G$ is set in the context, we write $\radchi{\rho}(X)$ for $\radchi{\rho}_G(X)$.
We also omit the subscript $G$ in the notation for distances and neighborhoods.

\subsection*{Fat minors and large-scale dimension}

To study the large-scale geometry of graphs, we consider such colorings at every distance scale.
At scale $\delta$, we regard vertices at distance at most $\delta$ as adjacent and measure the radii of balls in units of $\delta$.
This amounts to considering the parameter $\radchi{\rho}$ on the graph $G^\delta$.

The \emph{Assouad--Nagata dimension} of a graph class $\calG$ is the minimum integer $c$ for which there exists a constant $\rho$ such that for every graph $G\in\calG$ and every integer $\delta\geq 1$, we have $\radchi{\rho}(G^\delta)\leq c+1$.
If there is no such $c$, the dimension is infinite.
Allowing $\rho$ to depend on $\delta$ in this definition, we obtain the definition of the \emph{asymptotic dimension} of $\calG$.
Indeed, a set of vertices contained in a ball of radius $\rho$ in $G^\delta$ has diameter at most $2\rho\delta$ in $G$, and a non-empty set of vertices of diameter at most $\rho\delta$ in $G$ is contained in the ball of radius $\rho$ in $G^\delta$ around any of its vertices.

Bonamy, Bousquet, Esperet, Groenland, Liu, Pirot, and Scott \cite[Theorems 1.1 and~1.2]{bonamy-et-al} proved that every proper minor-closed graph class has asymptotic dimension at most $2$, and at most $1$ if it excludes a planar graph as a minor.
Distel~\cite{distel} and Liu~\cite{liu} independently proved the same bounds for Assouad--Nagata dimension.
Do these bounds extend to classes of graphs excluding a fixed \emph{fat minor}?
We use the following definition of a fat minor from \cite[Definition~3.5]{hickingbotham-et-al}.

Let $G$ and $H$ be graphs and $d$ be a positive integer.
A \emph{$d$-fat minor model} of $H$ in $G$ comprises a non-empty connected set $B_v\subseteq V(G)$ for every vertex $v$ of $H$, called a \emph{branch set}, and a non-empty connected set $B_e\subseteq V(G)$ for every edge $e$ of $H$, called a \emph{connecting set}, such that
\begin{itemize}
\item $B_v\cap B_e\neq\emptyset$ for every vertex $v$ and every edge $e$ of $H$ incident with $v$,
\item $d_G(B_x,B_y)\geq d$ for all other pairs of distinct $x,y\in V(H)\cup E(H)$.
\end{itemize}
In particular, any two connecting sets are at distance at least $d$ from each other, even when the two edges that they represent have a common end.
We say that $H$ is a \emph{$d$-fat minor} of $G$ if there is a $d$-fat minor model of $H$ in $G$.

Bonamy et~al.\ \cite[Question~5]{bonamy-et-al} asked whether the asymptotic dimension of the class of graphs that exclude $H$ as a $d$-fat minor is bounded by an absolute constant independent of $H$ and $d$.
The \emph{coarse Hadwiger conjecture} of Georgakopoulos and Papasoglu \cite[Conjecture~1.3]{georgakopoulos-papasoglu} asserts that for all positive integers $n$ and $d$, the class of graphs that exclude $K_{n+1}$ as a $d$-fat minor has Assouad--Nagata dimension at most $n-1$.
We prove the following weaker version of the coarse Hadwiger conjecture, formulated in \cite[Conjecture~1.1]{hickingbotham-et-al}.

\begin{theorem}\label{thm:coarse-hadwiger}
For every graph\/ $H$, there is a constant\/ $c_H$ such that for every\/ $d$, the class of graphs that exclude\/ $H$ as a\/ $d$-fat minor has Assouad--Nagata dimension at most\/ $c_H$.
\end{theorem}

The constant $\rho$ in the definition of Assouad--Nagata dimension that we obtain in the proof of Theorem~\ref{thm:coarse-hadwiger} is linear in $d$ for fixed $H$.
The following bounds on $c_H$ were previously known.
\begin{itemize}
\item For $H=K_{2,t}$, the bound $c_H=1$ follows from a lemma of Bonamy et~al.\ \cite[Lemma~7.1]{bonamy-et-al} extending a result of Fujiwara and Papasoglu~\cite{fujiwara-papasoglu} for $t=3$.
\item One can also take $c_H=1$ for $H=K_4$ \cite[Theorem~2]{albrechtsen-et-al}, for trees \cite[Theorem~1.4]{nguyen-scott-seymour}, and for disjoint unions of triangles~\cite{albrechtsen-bonamy-bourneuf-davies}.
For fixed $H$ and $d$, the cited results yield uniform quasi-isometries to a class of graphs of bounded treewidth, which has Assouad--Nagata dimension at most $1$~\cite{distel,liu}.
The bound carries over to subgraphs and, by \cite[Lemma~5.3]{georgakopoulos-papasoglu}, to subdivisions of $H$, so this covers all forests and all disjoint unions of cycles.
The case of a single cycle already follows from Manning's characterization of quasi-trees \cite[Theorem~4.6]{manning} (see~\cite[Theorem~3.1]{georgakopoulos-papasoglu}).
\item Hickingbotham, Illingworth, Micek, and Walczak \cite[Theorem~1.2]{hickingbotham-et-al} proved that one can take $c_H=2^{\size{V(H)}}-1$ for every planar graph $H$.
\end{itemize}

Any absolute bound in the question of Bonamy et~al.\ must be at least $2$.
Indeed, the class of two-dimensional grids excludes all non-planar graphs as fat minors and has asymptotic dimension exactly $2$ \cite[Section~1.2]{bonamy-et-al}.
In the follow-up paper~\cite{follow-up}, we will present a proof of the absolute bound of $2$ on the Assouad--Nagata dimension of any class of graphs excluding a fixed graph as a fat minor.

\subsection*{Induced subdivisions and chromatic number}

We now turn to the second of our two results.
The chromatic number $\chi(G)$ of a graph $G$ is at least its clique number $\omega(G)$, which is the maximum size of a clique in $G$.
A classical problem in graph coloring is to find structural conditions on $G$ that yield an upper bound on $\chi(G)$ in terms of $\omega(G)$.
Since $\chi(G)=\radchi{0}(G)$, we can relax the problem by asking for such a bound on $\radchi{\rho}(G)$ for some fixed positive radius $\rho$.
For graphs excluding induced subdivisions of a fixed graph, the distinction between these two questions is essential.

A graph class is \emph{hereditary} if it is closed under taking induced subgraphs.
A hereditary graph class $\calG$ is \emph{$\chi$-bounded} if there is a function $f\colon\setN\to\setN$ such that every graph $G\in\calG$ satisfies $\chi(G)\leq f(\omega(G))$.
A \emph{subdivision} of a graph $H$ is a graph obtained from $H$ by replacing every edge by a path of positive length, all internal vertices of the paths being new and pairwise distinct.

A well-known and influential conjecture of Scott \cite[Conjecture~8]{scott} postulated that for every graph $H$, the class of graphs that exclude induced subdivisions of $H$ is $\chi$-bounded.
Scott~\cite{scott} proved that this holds for every forest $H$.
When $H$ is a cycle of length $\ell$, the conjecture asserts that the class of graphs with no induced cycle of length at least $\ell$ is $\chi$-bounded, which was originally conjectured by Gyárfás~\cite{gyarfas} and later proved by Chudnovsky, Scott, and Seymour~\cite{chudnovsky-scott-seymour-iii}.
Scott and Seymour \cite{scott-seymour-vi} generalized the results for trees and cycles to \emph{banana trees}, obtained from trees by replacing each edge by one or more paths with the same ends, all internal vertices of the paths being new and pairwise distinct.
Scott's conjecture was also proved for all graphs on at most four vertices~\cite{chudnovsky-penev-scott-trotignon,leveque-maffray-trotignon}, for $K_4$ with one edge subdivided once~\cite{esperet-trotignon}, and for every graph obtained from a complete bipartite graph by adding a vertex whose neighborhood consists of two vertices in the same part~\cite{cameron-sintiari-spirkl}, which includes $K_4$ with two disjoint edges each subdivided once.

Scott's conjecture was disproved by Pawlik, Kozik, Krawczyk, Lasoń, Micek, Trotter, and Walczak~\cite{pawlik-et-al}, who showed that a particular sequence of triangle-free graphs with arbitrarily large chromatic number can be represented as intersection graphs of straight-line segments in the plane.
Such intersection graphs exclude induced subdivisions of every graph obtained from a non-planar graph by subdividing every edge once~\cite{sinden}.
The said sequence of graphs $(B_k)_{k\geq 1}$ was discovered by Burling~\cite{burling} and used in his proof that the class of intersection graphs of axis-parallel boxes in $\setR^3$ is not $\chi$-bounded.
We do not provide the definition of $B_k$ here, as it is not needed in this paper.
The reader can find it, e.g., in~\cite{abrishami-et-al,chudnovsky-scott-seymour-v,scott-seymour-survey}.
The key properties are that $B_k$ is triangle-free, $B_k$ is an induced subgraph of $B_{k+1}$, and $\chi(B_k)=k$.

Thus Scott's conjecture fails in general.
We prove that the relaxation suggested above holds for every graph $H$.

\begin{theorem}\label{thm:scott-seymour}
For every graph\/ $H$, there are a positive integer\/ $\rho$ and a function\/ $f\colon\setN\to\setN$ such that every graph\/ $G$ that excludes induced subdivisions of\/ $H$ satisfies\/ $\radchi{\rho}(G)\leq f(\omega(G))$.
\end{theorem}

What does this tell us about proper colorings?
Suppose that every ball of radius $\rho$ in a graph $G$ has chromatic number at most $\ell$.
Take a coloring witnessing $\radchi{\rho}(G)=k$ and properly color each monochromatic component with at most $\ell$ colors.
Assigning to each vertex the pair consisting of its original color and its new color gives a proper coloring of $G$ with at most $k\ell$ colors.
Since $\rho\geq 1$, every clique is contained in a ball of radius $\rho$, so $\omega(G)\leq\ell$.
Thus, for graphs excluding induced subdivisions of $H$, Theorem~\ref{thm:scott-seymour} bounds $k$ and hence $\chi(G)$ in terms of $\ell$.

Formally, for an integer $\rho\geq 1$, a hereditary graph class $\calG$ is called \emph{$\rho$-controlled} if there is a function $f\colon\setN\to\setN$ such that every graph $G\in\calG$ satisfies
\[\chi(G)\leq f\biggl(\max_{v\in V(G)}\chi\bigl(G[N_G^\rho[v]]\bigr)\biggr){.}\]
This concept comes from a general approach to proving $\chi$-boundedness that Scott~\cite{scott} pioneered in his proof for excluded subdivisions of a forest.
The approach consists of two steps: first to prove that the class is $\rho$-controlled for some $\rho$, and then to use this fact to prove $\chi$-boundedness.
As we have seen above, Theorem~\ref{thm:scott-seymour} establishes the first step: it implies that for every graph $H$, the class of graphs that exclude induced subdivisions of $H$ is $\rho$-controlled for some $\rho$.
A reduction due to Chudnovsky, Scott, and Seymour \cite[Theorem~1.10]{chudnovsky-scott-seymour-v} then implies that the class of graphs that exclude induced subdivisions of $H$ is $2$-controlled, as conjectured by Scott and Seymour \cite[Conjecture~1.10]{scott-seymour-vi}.

The work of Abrishami, Briański, Davies, Du, Masaříková, Rzążewski, and Walczak~\cite{abrishami-et-al} allows us to return to Scott's original conjecture and identify the precise role of Burling's construction in its failure.
For a graph $G$, let $\beta(G)$ denote the maximum $k$ such that $B_k$ is an induced subgraph of $G$.
A hereditary graph class $\calG$ is \emph{Burling-controlled} if there is a function $f\colon\setN\times\setN\to\setN$ such that every graph $G\in\calG$ satisfies $\chi(G)\leq f(\omega(G),\beta(G))$.
Abrishami et~al.\ \cite[Theorem~1.5]{abrishami-et-al} proved that every $\rho$-controlled hereditary graph class excluding induced subdivisions of a fixed graph, where $\rho\geq 2$, is Burling-controlled.
Thus Theorem~\ref{thm:scott-seymour} has the following consequence, conjectured by Chudnovsky, Scott, and Seymour \cite[Conjecture~2.1]{chudnovsky-scott-seymour-v}.

\begin{corollary}\label{cor:burling-control}
For every graph\/ $H$, the class of graphs that exclude induced subdivisions of\/ $H$ is Burling-controlled.
\end{corollary}

In other words, a hereditary graph class excluding induced subdivisions of a fixed graph is $\chi$-bounded if and only if it excludes some $B_k$.
Indeed, in one direction, excluding $B_k$ implies $\beta(G)<k$, as $B_k$ is an induced subgraph of every subsequent graph of Burling's construction.
In the other direction, the graphs $B_k$ themselves witness that the class is not $\chi$-bounded.
In this sense, Burling's construction is the only counterexample to Scott's conjecture.
This also leads to a characterization of graphs $H$ for which Scott's conjecture holds: the class of graphs that exclude induced subdivisions of $H$ is $\chi$-bounded if and only if some subdivision of $H$ is an induced subgraph of $B_k$ for sufficiently large $k$.

\subsection*{Limitations of Theorem~\ref{thm:scott-seymour}}

Theorem~\ref{thm:scott-seymour} differs from Theorem~\ref{thm:coarse-hadwiger} in two respects: it concerns only scale $1$, and it introduces an additional dependence on the clique number.
Both limitations arise already for the class of line graphs, which excludes induced subdivisions of the claw $H=K_{1,3}$, since the neighborhood of each vertex of a line graph is the union of two cliques.

First, even the class of claw-free graphs of clique number at most $3$ has infinite Assouad--Nagata dimension.
Indeed, consider the line graphs of cubic expanders.
They have clique number $3$ and are uniformly quasi-isometric to these expanders.
Specifically, mapping each vertex of an expander to an arbitrary incident edge changes distances by at most $1$, and every vertex of the line graph is at distance at most $1$ from the image.
As observed by Bonamy et~al.\ \cite[Section~1.2]{bonamy-et-al}, it follows from the work of Gromov~\cite{gromov} that cubic expanders have unbounded asymptotic dimension.
Hence so do their line graphs.

Second, the function $f$ in Theorem~\ref{thm:scott-seymour} must grow at least linearly.
Fix integers $\rho\geq 1$ and $d\geq 2$, and let $F$ be a $d$-regular graph of girth greater than $2\rho+3$, which exists by a theorem of Erdős and Sachs \cite[Satz~1]{erdos-sachs}.
Let $G=L(F)$, so $\omega(G)=d$.
A coloring witnessing $\radchi{\rho}(G)=k$ gives an edge coloring of $F$ with $k$ colors.
All edges in a ball of radius $\rho$ in $G$ centered at an edge $uv$ of $F$ have both ends in $N_F^{\rho+1}[u]$, which induces a tree by the girth assumption.
Thus each color class forms a forest on $V(F)$.
Writing $n=\size{V(F)}$, we obtain
\[\frac{dn}{2}=\size{E(F)}\leq k(n-1){,}\]
and hence $\radchi{\rho}(G)>d/2=\omega(G)/2$.

\subsection*{Overview of the proofs}

Lemma~\ref{lem:fat-minor-powers} reduces Theorem~\ref{thm:coarse-hadwiger} to the case of $3$-fat minors at scale $1$.
In both proofs, we seek to construct the excluded structure in a graph $G$ for which $\radchi{R}(G)$ is large, while $\radchi{R}(N_G^R[v])=1$ for every vertex $v$ of $G$.
We formulate the common part of the proofs in terms of a maxing submeasure on a graph, defined in Section~\ref{sec:preliminaries}.
In Section~\ref{sec:base-configuration}, we follow a construction of Hickingbotham, Illingworth, Micek, and Walczak~\cite{hickingbotham-et-al}.
It comprises a number of connected sets called rows and, for each vertex $x$ of some set $X$, typically of large measure, a walk starting at $x$ and meeting all the rows.
We call this walk a column and $x$ its root.
Each row gives rise to a linear ordering of the columns.
In Section~\ref{sec:routing}, we show how to use differences between these orderings to construct a $3$-fat minor model of a complete graph with prescribed roots.
If this fails, we find a large set of columns on which many of the orderings agree in a sense made precise in Section~\ref{sec:routing}.
We then join pairs of columns by edges between their roots.
We find suitable edges using a result on ordered matchings due to Briański, Davies, and Walczak~\cite{brianski-davies-walczak}, proved in Section~\ref{sec:ordered-matchings}.
We complete the proof of Theorem~\ref{thm:coarse-hadwiger} in Section~\ref{sec:coarse-hadwiger}.
For Theorem~\ref{thm:scott-seymour}, we first need to find suitable vertices to represent the vertices of $H$ in an induced subdivision of $H$.
We do this in Section~\ref{sec:star-subdivisions}, adapting a construction of Scott and Seymour~\cite{scott-seymour-vi}.
We complete the proof in Section~\ref{sec:scott-seymour}, suitably adapting the proof of Theorem~\ref{thm:coarse-hadwiger}.

\section{Preliminaries}
\label{sec:preliminaries}

Let $\setN=\set{0,1,2,\ldots}$ and $[n]=\set{1,\ldots,n}$ for every $n\in\setN$.
Two disjoint sets of vertices of a graph are \emph{anticomplete} to each other if there is no edge between them.

We first use an argument of Davies, Hickingbotham, Illingworth, and McCarty~\cite[proof of Theorem~2]{davies-et-al} to reduce Theorem~\ref{thm:coarse-hadwiger} to bounding $\radchi{R}(G)$ for graphs $G$ that exclude $H$ as a $3$-fat minor.

\begin{lemma}\label{lem:fat-minor-powers}
Let\/ $H$ be a graph and let\/ $R$ and\/ $C$ be positive integers such that\/ $\radchi{R}(G)\leq C$ for every graph\/ $G$ that excludes\/ $H$ as a\/ $3$-fat minor.
Then for every positive integer\/ $d$, the class of graphs that exclude\/ $H$ as a\/ $d$-fat minor has Assouad--Nagata dimension at most\/ $C-1$, with\/ $\rho=R\max(1,d-1)$.
\end{lemma}

\begin{proof}
First, we show that if $H$ is a $3$-fat minor of $G^r$ for some positive integer $r$, then $H$ is an $(r+1)$-fat minor of $G$.
For each branch set and each connecting set of a $3$-fat minor model of $H$ in $G^r$, take a spanning tree of the subgraph of $G^r$ induced by the set and add to the set the vertices of a shortest path in $G$ for each edge of the tree.
The sets thus obtained are connected in $G$ and retain all required intersections.
Every vertex added to a set is at distance at most $\lfloor r/2\rfloor$ in $G$ from the original set.
Any two sets at distance at least $3$ in $G^r$ are at distance at least $2r+1$ in $G$, so after the additions they are at distance at least $2r+1-2\lfloor r/2\rfloor\geq r+1$ in $G$.

Now, let $G$ be a graph that excludes $H$ as a $d$-fat minor, let $\delta\geq 1$ be an integer, and let $r=\max(\delta,d-1)$.
Since $r+1\geq d$, it follows that $G^r$ excludes $H$ as a $3$-fat minor, so $\radchi{R}(G^r)\leq C$.
Fix a coloring witnessing $\radchi{R}(G^r)\leq C$.
Since $\delta\leq r$, every monochromatic component of $G^\delta$ is contained in a monochromatic component of $G^r$.
Since $r\leq\delta\max(1,d-1)$, every ball of radius $R$ in $G^r$ is contained in a ball of radius $R\max(1,d-1)$ in $G^\delta$.
Consequently,
\[\radchi{R\max(1,d-1)}(G^\delta)\leq C{,}\]
as required.
\end{proof}

A \emph{submeasure} on a graph $G$ is a mapping $\mu$ from the subsets of $V(G)$ to nonnegative integers such that $\mu(\emptyset)=0$, $X\subseteq Y$ implies $\mu(X)\leq\mu(Y)$, and $\mu(X\cup Y)\leq\mu(X)+\mu(Y)$.
We refer to $\mu(X)$ as the measure of $X$.
A submeasure $\mu$ is \emph{maxing} if
\begin{equation}\label{eq:anticomplete-measure}
\mu(X\cup Y)=\max(\mu(X),\mu(Y))\quad\text{if }X\text{ and }Y\text{ are anticomplete to each other.}
\end{equation}
In particular, if $\mu$ is maxing, then for every non-empty set $X\subseteq V(G)$, there is a connected component $C$ of $G[X]$ such that $\mu(C)=\mu(X)$.

The parameters $\radchi{\rho}$ for $\rho\geq 0$ are maxing submeasures on $G$.
Indeed, we can use disjoint sets of colors for $X$ and $Y$ in general, and we can use the same set of colors if $X$ and $Y$ are anticomplete to each other.
Furthermore, $\radchi{\rho}(N^\rho[v])=1$ for every vertex $v$ of $G$.

We will frequently use the following simple observation.
Let $\mu$ be a submeasure on $G$ and let $X$ be a linearly ordered set of vertices of $G$ such that $\mu(\set{x})\leq 1$ for all $x\in X$.
If $\mu(X)\geq c_1+c_2$, then we can partition $X$ into a prefix of measure $c_1$ and a suffix of measure at least $c_2$.
Indeed, adding one vertex to a set increases its measure by at most one.
Consequently, if $Y$ and $Z$ are disjoint subsets of $X$ each of measure at least $2c$, then there are $Y'\subseteq Y$ and $Z'\subseteq Z$ each of measure at least $c$ such that all members of one of the sets $Y'$ and $Z'$ precede all members of the other.
To see this, cut $X$ into a prefix and a suffix each intersecting $Y$ in a set of measure at least $c$.
One of them intersects $Z$ in a set of measure at least $c$, so we can take this intersection for $Z'$ and the intersection of the other with $Y$ for $Y'$.

\section{Base configuration}
\label{sec:base-configuration}

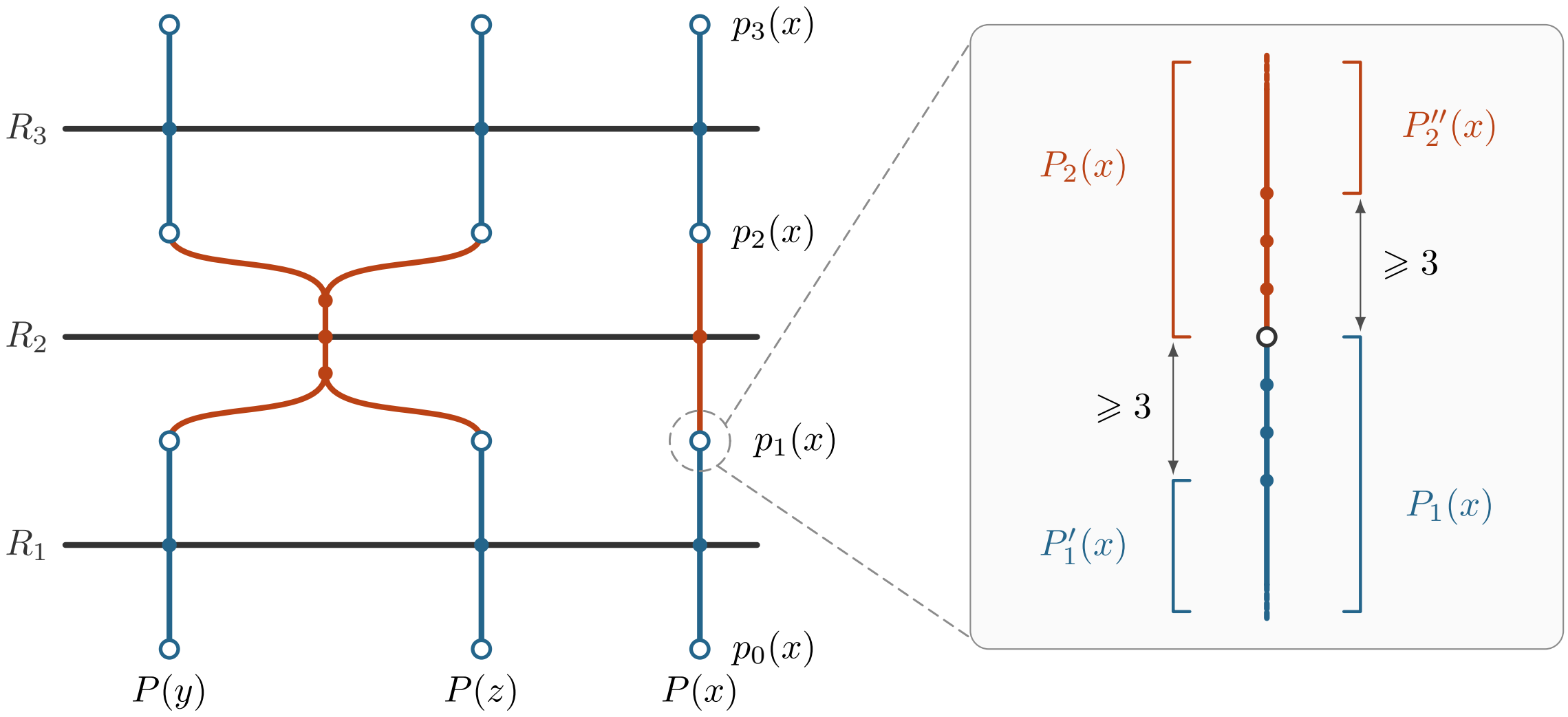
\begin{figure}[t]
\centering
\begin{tikzpicture}[
  font=\small, line cap=round, line join=round, >=latex, yscale=-1,
  row/.style={black!80,line width=1.6pt},
  column/.style={columnblue,line width=1.55pt},
  section path/.style={highlight,line width=1.55pt},
  joint/.style={circle,draw,fill=white,inner sep=1.7pt,line width=1pt},
  guide/.style={black!45,densely dashed,line width=.55pt},
]
\foreach \i/\level in {1/-1,2/-3,3/-5}
  \draw[row] (-.45,\level) node[left] {$R_{\i}$} -- (6.2,\level);
\foreach \pos in {.55,3.55} {
  \draw[section path] (\pos,-2)
    .. controls (\pos,-2.43) and (2.05,-2.15) .. (2.05,-2.65);
  \draw[section path] (2.05,-3.35)
    .. controls (2.05,-3.85) and (\pos,-3.57) .. (\pos,-4);
}
\draw[section path] (2.05,-2.65) -- (2.05,-3.35) (5.65,-2) -- (5.65,-4);
\foreach \level in {-2.65,-3,-3.35}
  \fill[highlight] (2.05,\level) circle (2pt);
\fill[highlight] (5.65,-3) circle (2pt);
\foreach \pos/\lab in {.55/y,3.55/z,5.65/x} {
  \node[below=3pt] at (\pos,0) {$P(\lab)$};
  \draw[column] (\pos,0) -- (\pos,-2) (\pos,-4) -- (\pos,-6);
  \foreach \level in {0,-2,-4,-6}
    \node[columnblue,joint] at (\pos,\level) {};
  \foreach \level in {-1,-5}
    \fill[columnblue] (\pos,\level) circle (2pt);
}
\foreach \i/\level/\gap in {0/0/5,1/-2/11,2/-4/5,3/-6/5}
  \node[right=\gap pt] at (5.65,\level) {$p_{\i}(x)$};

\draw[guide] (5.65,-2) circle (.29);
\draw[guide] (5.65,-2) ++(55:.29) -- (8.32,-.06);
\draw[guide] (5.65,-2) ++(-33:.29) -- (8.32,-5.94);
\draw[black!45,fill=black!2,rounded corners=5pt] (8.25,0) rectangle (13.95,-6);
\begin{scope}[shift={(11.1,-3)}]
  \foreach \sign/\col/\i in {1/columnblue/1,-1/highlight/2} {
    \begin{scope}[yscale=\sign,xscale=\sign]
      \draw[\col,line width=1.55pt] (0,0) -- (0,2.38);
      \draw[\col,line width=1.55pt,densely dotted] (0,2.38) -- (0,2.73);
      \foreach \k in {1,2,3}
        \fill[\col] (0,.46*\k) circle (1.85pt);
      \draw[\col,line width=.85pt] (.74,0) -- (.9,0) -- (.9,2.64) -- (.74,2.64);
      \draw[\col,line width=.85pt] (-.74,1.38) -- (-.9,1.38) -- (-.9,2.64) -- (-.74,2.64);
      \draw[black!70,<->] (-.9,.05) -- (-.9,1.33);
    \end{scope}
    \node[\col] at (1.76*\sign,1.63*\sign) {$P_{\i}(x)$};
    \node at (-1.38*\sign,.69*\sign) {$\geq 3$};
  }
  \node[columnblue] at (-1.76,2.01) {$P_1'(x)$};
  \node[highlight] at (1.76,-2.01) {$P_2''(x)$};
  \node[black!80,joint] at (0,0) {};
\end{scope}
\end{tikzpicture}
\caption{An $X$-labeled configuration of height $3$ with $X=\set{x,y,z}$.
Open circles mark distinguished vertices.
Only the column sections $P_2(x)$, $P_2(y)$, and $P_2(z)$, shown in orange, allow distances less than $6$ to $R_2$.
The sections $P_2(y)$ and $P_2(z)$ share a subwalk and meet $R_2$ at the same vertex.
The inset shows both separations at $p_1(x)$.}
\label{fig:labeled-configuration}
\end{figure}

Let $G$ be a graph.
A \emph{walk} in $G$ is a sequence of vertices such that consecutive vertices are adjacent in $G$.
When speaking of sets of vertices, we identify a walk with the set of its vertices.
For a walk $P=(v_0,\ldots,v_\ell)$, let $P'$ and $P''$ denote the walks obtained from $P$ by omitting the last three and the first three vertices, respectively, taking both to be empty if $\ell<3$.
Let $X$ be a finite set of \emph{labels} and $h$ be a positive integer.
An \emph{$X$-labeled configuration} of \emph{height} $h$ in $G$ comprises
\begin{itemize}
\item connected sets $R_1,\ldots,R_h$ called \emph{rows},
\item walks $P(x)$ for all $x\in X$ called \emph{columns}, where each column $P(x)$ is a concatenation of walks $P_1(x),\ldots,P_h(x)$ called \emph{column sections},
\item distinguished vertices $p_0(x),\ldots,p_h(x)$ for all $x\in X$, where $P_i(x)$ is a walk from $p_{i-1}(x)$ to $p_i(x)$ for $i\in[h]$, the vertex $p_0(x)$ being called the \emph{root} of the column $P(x)$,
\end{itemize}
which further satisfy the following intersection and separation conditions.
\begin{itemize}
\item $d(R_i,R_j)\geq 6$ for all distinct $i,j\in[h]$,
\item $R_i\cap P_i(x)\neq\emptyset$ for all $i\in[h]$ and $x\in X$,
\item $d(R_i,P_j(x))\geq 6$ for all distinct $i,j\in[h]$ and all $x\in X$,
\item $d(P_i(x),P_j(y))\geq 6$ for all $i,j\in[h]$ with $\size{i-j}\geq 2$ and all $x,y\in X$,
\item $d(P_i'(x),P_{i+1}(x))\geq 3$ and $d(P_i(x),P_{i+1}''(x))\geq 3$ for all $i\in[h-1]$ and $x\in X$.
\end{itemize}
For $i<h$, every vertex of $P_i(x)$ at distance at most $2$ from $R_i$ belongs to $P_i'(x)$.
Indeed, the last three vertices of $P_i(x)$ are at distance at most $2$ from $p_i(x)\in P_{i+1}(x)$ and thus at distance at least $6-2=4$ from $R_i$.
In particular, $P_i'(x)$ is non-empty.
The analogous observation holds for $P_i''(x)$ when $i>1$.
Note that for different labels $x,y\in X$, there is no lower bound on the distance between the columns $P(x)$ and $P(y)$.
They may intersect or even coincide.
See Figure~\ref{fig:labeled-configuration} for an example.

For $U\subseteq X$ and $i\in[h]$, let $P(U)=\bigcup_{x\in U}P(x)$ and $P_i(U)=\bigcup_{x\in U}P_i(x)$.

If $X\subseteq V(G)$ and every vertex $x\in X$ is the root of its column $P(x)$, then such a configuration is called \emph{$X$-rooted}.
The configuration is called \emph{$\rho$-bounded}, for an integer $\rho\geq 1$, if the lengths of the walks $P_1(x),\ldots,P_h(x)$ sum up to at most $\rho$ for each $x\in X$.
In particular, in a $\rho$-bounded $X$-rooted configuration, we have $P(x)\subseteq N^\rho[x]$ for every $x\in X$.

The following lemma is a variant of the construction of Hickingbotham, Illingworth, Micek, and Walczak \cite[Section~5]{hickingbotham-et-al}.
We include the proof for completeness and because we will also make use of a bound on the lengths of the walks forming the columns.

\begin{lemma}[Hickingbotham, Illingworth, Micek, and Walczak]\label{lem:configuration}
For every positive integer\/ $h$, there are constants\/ $\rho$ and\/ $\sigma$ such that the following holds.
Let\/ $G$ be a graph and\/ $\mu$ be a maxing submeasure on\/ $G$ satisfying
\[\mu(V(G))>2^h\!\max_{v\in V(G)}\mu(N^\sigma[v]){.}\]
Then there are a set\/ $X\subseteq V(G)$ with\/ $\mu(X)\geq 2^{-h}\mu(V(G))$ and a\/ $\rho$-bounded\/ $X$-rooted configuration of height\/ $h$ in\/ $G$.
\end{lemma}

\begin{proof}
Let $\rho=44h^2$ and $\sigma=33h$.
We first construct a sequence of connected sets $X_h\supseteq X_{h-1}\supseteq\cdots\supseteq X_0$ such that $\mu(X_i)\geq 2^{i-h}\mu(V(G))$ for every $i\in\set{0,\ldots,h}$.
Then, for every $x\in X_0$, we construct the column $P(x)$ proceeding in the opposite order of the indices.

Let $X_h$ be a connected component of $G$ with $\mu(X_h)=\mu(V(G))$.
For $i=h,\ldots,1$ in this order, once $X_i$ has been constructed, let
\[D_i=N^{11i-6}[X_i]{,}\qquad E_i=N^{11i}[X_i]{.}\]
Since $X_i$ is connected, so is $D_i$.
Perform a breadth-first search in $G[D_i]$ starting at an arbitrary vertex $v_i\in D_i$, and let $\pi_i(v)=d_{G[D_i]}(v_i,v)$ for every $v\in D_i$.
The sets of vertices of $X_i$ with different values of $\pi_i$ of the same parity are pairwise anticomplete to one another.
Consequently, by subadditivity and \eqref{eq:anticomplete-measure}, there is a value $\ell_i$ of $\pi_i$ such that some connected component $X_{i-1}$ of $G[\set{v\in X_i\colon\pi_i(v)=\ell_i}]$ satisfies
\[\mu(X_{i-1})\geq\tfrac12\mu(X_i)\geq 2^{i-1-h}\mu(V(G))>\mu(N^\sigma[v_i]){.}\]
In particular, $\ell_i>\sigma$.

Let $X=E_0=X_0$.
For every $i\in[h]$, let
\[\alpha_i=\ell_i-11(i-1){,}\qquad R_i=\set{v\in D_i\colon\pi_i(v)\leq\alpha_i-6}{.}\]
Since $\ell_i>\sigma=33h$, we have $\alpha_i>22i$, so $R_i$ is a non-empty ball in $G[D_i]$ and thus is connected.
We have
\begin{equation}\label{eq:row-separation}
N^5[E_{i-1}]\subseteq D_i{,}\qquad
\pi_i(v)\geq\alpha_i\text{ for all }v\in E_{i-1}{,}\qquad
d(R_i,E_{i-1})\geq 6{.}
\end{equation}
Indeed, the first inclusion follows from $X_{i-1}\subseteq X_i$ and $11(i-1)+5=11i-6$.
Every vertex of $E_{i-1}$ is joined to a vertex of $X_{i-1}$ by a path of length at most $11(i-1)$ contained in $E_{i-1}$, whence the second assertion.
The third follows, as every path of length less than $6$ starting in $E_{i-1}$ stays in $D_i$ and thus cannot join vertices whose values of $\pi_i$ differ by at least $6$.

Fix $x\in X$ and let $p_0(x)=x$.
For $i=1,\ldots,h$ in this order, suppose that $p_{i-1}(x)\in E_{i-1}$ and $\pi_i(p_{i-1}(x))=\alpha_i$, which clearly holds for $i=1$.
Starting at $p_{i-1}(x)$, follow a shortest path to $v_i$ in $G[D_i]$ for $22i$ steps, reaching a vertex $y\in R_i$.
Then follow a shortest path from $y$ to $X_i$ in $G$, reaching a vertex $z\in X_i$ in at most $11i-6$ steps.
If $i<h$, follow a shortest path from $z$ to $v_{i+1}$ in $G[D_{i+1}]$ for $11i$ steps.
Let $p_i(x)$ be the vertex at which we stop, and let $P_i(x)$ be the walk thus obtained.
We have $P_i(x)\subseteq E_i$ and, if $i<h$,
\[\pi_{i+1}(p_i(x))=\pi_{i+1}(z)-11i=\ell_{i+1}-11i=\alpha_{i+1}{,}\]
as required for the next step.
The length of $P_i(x)$ is at most $22i+11i+11i=44i\leq 44h$.
Figure~\ref{fig:configuration} illustrates the construction of $P_i(x)$ for $1<i<h$.

\begin{figure}[t]
\centering
\begin{tikzpicture}[
  font=\small, line cap=round, line join=round, >=latex,
  outer/.style={draw=black!50,fill=black!2,line width=.6pt},
  inner/.style={draw=black!55,fill=white,dashed,line width=.6pt},
  previous/.style={columnblue,line width=1.55pt},
  section path/.style={highlight,line width=1.55pt},
  joint/.style={circle,draw,fill=white,inner sep=1.7pt,line width=1pt},
]
\foreach \radius/\style in {3.25/outer,2.55/inner}
  \path[\style] (3.25,\radius) -- (11.8,\radius)
    arc (90:-90:\radius) -- (3.25,-\radius) arc (-90:-270:\radius) -- cycle;
\path[draw=highlight!75,fill=highlight!7,line width=.65pt]
  (8,.32) -- (8,2.05) arc (180:90:.5) -- (11.8,2.55)
  arc (90:-90:2.55) -- (8.5,-2.55) arc (-90:-180:.5) -- cycle;
\node at (6.6,2.9) {$E_i$};
\node at (6.6,2.14) {$D_i$};
\node at (10.95,2.05) {$R_i$};

\begin{scope}[yshift=.32cm]
  \foreach \radius/\style in {1.9/outer,1.15/inner}
    \path[\style,draw=columnblue!75,fill=columnblue!6] (3.25,\radius) -- (4.6,\radius)
      arc (90:-90:\radius) -- (3.25,-\radius) arc (-90:-270:\radius) -- cycle;
  \node at (3.9,1.52) {$E_{i-1}$};
  \node at (3.9,.7) {$D_{i-1}$};
  \coordinate (start) at (4.6,0);
  \coordinate (root) at (6.5,0);
  \coordinate (entry) at (8,0);
  \coordinate (y) at (11.8,0);
  \coordinate (v) at (13.7,0);
\end{scope}
\coordinate (z) at (11.8,-1.34);
\path (11.8,0) ++(-37:3.25) coordinate (end);
\draw[black!80,line width=1.6pt] (3.25,.32) -- (start)
  .. controls (5.4,-1.34) and (6.1,-1.34) .. (7.5,-1.34) -- (z);
\draw[black!80,line width=3.6pt] (3.25,.32) -- (start);
\node[below=2pt] at (3.9,.32) {$X_{i-1}$};
\node[below=2pt] at (9.5,-1.34) {$X_i$};

\draw[previous] (start) -- (root);
\draw[section path] (root) -- (y) -- (z) -- (end) coordinate[pos=.55] (arrow);
\draw[black!60,densely dashed] (y) -- (v);
\fill (v) circle (2pt) node[above=2pt] {$v_i$};
\draw[section path,->] (9.3,.32) -- (10.2,.32) node[midway,above=2pt] {$22i$};
\draw[section path,->] (y) ++(0,-.52) -- ++(0,-.65)
  node[midway,right=2pt] {$\leq 11i-6$};
\draw[section path,->] (z) -- (arrow) node[midway,below=3pt] {$11i$};
\foreach \j in {1,...,5}
  \fill[highlight] (6.5+.25*\j,.32) circle (1.5pt);
\fill[columnblue] (start) circle (2pt);
\node[highlight,joint] at (root) {};
\node[above=4pt,fill=white,inner sep=1pt] at (root) {$w_0$};
\node[below=3pt] at (7.25,.32) {$w_3$};
\fill[highlight] (entry) circle (2pt) node[black,above=4pt,fill=white,inner sep=1pt] {$w_6$};
\fill[highlight] (y) circle (2pt) node[black,above=2pt] {$y$};
\fill[highlight] (z) circle (2pt) node[black,below=2pt] {$z$};
\node[highlight,joint] at (end) {};
\node[below right=2pt] at (end) {$p_i(x)$};
\end{tikzpicture}
\caption{Construction of the column section $P_i(x)$ for $1<i<h$ in Lemma~\ref{lem:configuration}.
The blue segment is the final path of $P_{i-1}(x)$ from $X_{i-1}$ to $w_0=p_{i-1}(x)$.
The orange walk continues toward $v_i$, enters $R_i$ at $w_6$, turns at $y$ toward $X_i$, and turns again at $z$ toward $v_{i+1}$.
By \eqref{eq:walk-separation}, every vertex from $w_3$ onward is at distance at least $3$ from $E_{i-1}$.}
\label{fig:configuration}
\end{figure}
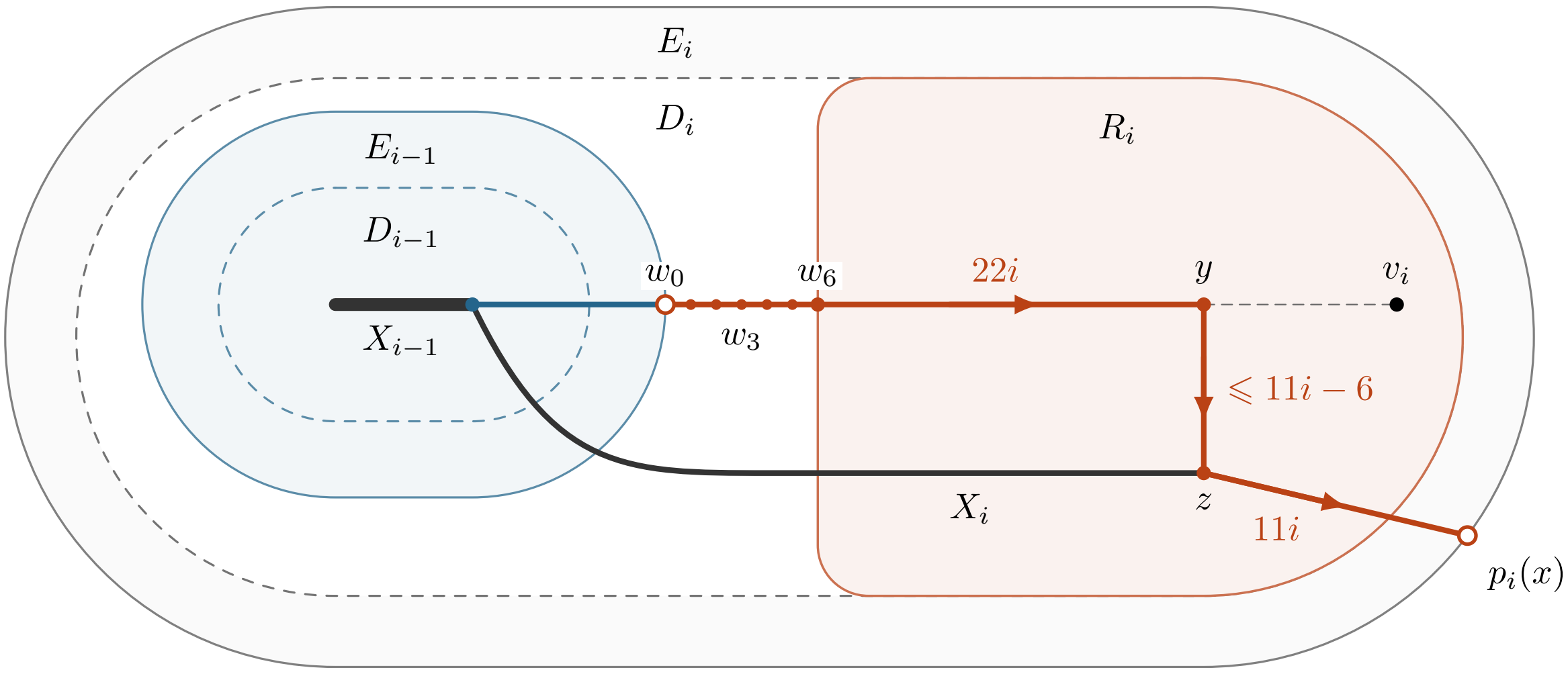

Let $2\leq i\leq h$ and write $P_i(x)=(w_0,\ldots,w_m)$.
We claim that for every $j\in\set{0,\ldots,m}$,
\begin{equation}\label{eq:walk-separation}
d(w_j,X_{i-1})\geq 11(i-1)+\min(j,3){.}
\end{equation}
Up to $z$ and, if $i<h$, for the first $11i-6$ steps after $z$, the walk stays in $D_i$ and satisfies $\pi_i(w_j)\leq\alpha_i-\min(j,3)$.
Indeed, in the first $22i$ steps we have $\pi_i(w_j)=\alpha_i-j$, and in the part under consideration that follows, $\pi_i$ can increase by at most $2(11i-6)<22i-3$.
Since every path of length at most $11(i-1)+3$ starting in $X_{i-1}$ stays in $D_i$, \eqref{eq:walk-separation} follows from $\ell_i=\alpha_i+11(i-1)$.
If $w_j$ is reached after $t>11i-6$ steps from $z$ on the last path, then $\pi_{i+1}(w_j)=\ell_{i+1}-t$, whence $d(w_j,X_i)=t$, as every path of length at most $t\leq 11i$ starting in $X_i$ stays in $D_{i+1}$.
Since $X_{i-1}\subseteq X_i$ and $11i-6>11(i-1)+3$, this proves \eqref{eq:walk-separation} also in this case.

By \eqref{eq:walk-separation}, $d(P_i(x),D_{i-1})\geq 6$ and $d(P_i''(x),E_{i-1})\geq 3$.
In particular, $d(P_{i-1}(x),P_i''(x))\geq 3$.
On the other hand, $P_{i-1}'(x)\subseteq N^{11(i-1)-3}[X_{i-1}]$, as the part of $P_{i-1}(x)$ preceding its last path lies in $D_{i-1}$ and only the first $11(i-1)-3$ steps of that path are retained.
Thus \eqref{eq:walk-separation} also gives $d(P_{i-1}'(x),P_i(x))\geq 3$.

Finally, let $1\leq i<j\leq h$.
We have $R_i\cup P_i(x)\subseteq E_i\subseteq E_{j-1}$, so \eqref{eq:row-separation} gives the required separation from $R_j$.
We have $R_i\subseteq D_{j-1}$ and, if $i\leq j-2$, also $P_i(x)\subseteq D_{j-1}$, so \eqref{eq:walk-separation} gives the required separations from $P_j(y)$ for every $y\in X$.
Since every $P_i(x)$ meets $R_i$ and the concatenation of the walks $P_1(x),\ldots,P_h(x)$ has length at most $\rho$, the proof is complete.
\end{proof}

\section{Routing}
\label{sec:routing}

Fix a set $X$ of labels and an $X$-labeled configuration of height $h$ in $G$, using notation from the previous section for it.
Note that we do not assume that the labels themselves are vertices of $G$.

For each $i\in[h]$, let $W_i$ be a word over the alphabet $X$ constructed as follows.
Traverse the row $R_i$ by a walk visiting all the vertices of $R_i$.
When encountering a vertex $v\in R_i$ (every time it is encountered), write down all labels $x\in X$ with $d(v,P(x))\leq 2$ in an arbitrary order.
The word $W_i$ thus obtained contains each label of $X$ at least once.
Let $\prec_i$ be the ordering of $X$ according to the \emph{first} occurrences of the labels in $W_i$.
For $A,Z\subseteq X$, we write $A\prec_i Z$ if $a\prec_i z$ for all $a\in A$ and $z\in Z$.

Suppose that $x,y\in X$ and $D\subseteq X$ are such that both $P(x)$ and $P(y)$ are at distance at least $5$ from $P(D)$.
If there are occurrences of $x$ and $y$ in $W_i$ with no occurrence of a label in $D$ between them, then we can join $P_i(x)$ to $P_i(y)$ by a walk at distance at least $3$ from $P(D)$ and with all internal vertices in $N[R_i]$.
Indeed, take the part of the walk traversing $R_i$ between the two visits at which $x$ and $y$ were written down, and extend it at both ends by paths of length at most $2$ to $P(x)$ and $P(y)$, respectively.
These paths necessarily end in $P_i(x)$ and $P_i(y)$, respectively.
An intermediate visit at distance at most $2$ from $P(D)$ would result in writing down a label in $D$ between $x$ and $y$, and both added paths, including their ends in $R_i$, are at distance at least $5-2=3$ from $P(D)$.
We will refer to the walk thus obtained as a \emph{connection} between $P_i(x)$ and $P_i(y)$.

Let
\[S=P(X)\cup N[R_1]\cup\cdots\cup N[R_h]{.}\]
Fix labels $a_1,\ldots,a_n\in X$ whose columns are at pairwise distance at least $5$.
We describe a routing process which, if successful, will produce a $3$-fat minor model of $K_n$ in $G$ with all vertices belonging to the set $S$.
The branch sets of the model will be walks in $S$ starting at the roots $p_0(a_1),\ldots,p_0(a_n)$ of the columns $P(a_1),\ldots,P(a_n)$.
Let
\[
S_0=\set{p_0(a_1),\ldots,p_0(a_n)}{,}\qquad
S_i=\bigcup_{j=1}^i\bigl(P_j(X)\cup N[R_j]\bigr)
\quad\text{for }i\in[h]{.}
\]
For $i=0,1,\ldots,h$ in order, we construct a graph $H^i$ with vertex set $[n]$ and a $3$-fat minor model of $H^i$ in $G$ with all vertices belonging to $S_i$, such that
\begin{itemize}
\item for each $j\in[n]$, the branch set representing vertex $j$ of $H^i$ is a walk $Q_j^i$ in $S_i$ from $p_0(a_j)$ to $p_i(x_j^i)$, where $x_1^i,\ldots,x_n^i$ are labels in $X$ whose columns are at pairwise distance at least $5$,
\item the connecting set representing each edge $jk$ of $H^i$ is a walk from a vertex in $Q_j^i$ to a vertex in $Q_k^i$ with all internal vertices in $N[R_r]$ for some $r\in[i]$.
\end{itemize}
We say that the walk $Q_j^i$ \emph{occupies} the column $P(x_j^i)$.
We aim at $H^h$ being the complete graph on $[n]$ after $h$ steps, which will give us the desired $3$-fat minor model of $K_n$ in $G$.

Initially, $H^0$ is edgeless, $x_j^0=a_j$ for every $j\in[n]$, and the walks $Q_1^0,\ldots,Q_n^0$ consist of just the roots $p_0(a_1),\ldots,p_0(a_n)$, respectively.
To turn $H^{i-1}$ and $Q_1^{i-1},\ldots,Q_n^{i-1}$ into $H^i$ and $Q_1^i,\ldots,Q_n^i$ for $i=1,\ldots,h$, we process row $R_i$ either by skipping it or by rerouting one walk through it to a different column.
We require that $d(P(x),P(y))\geq 5$ for all distinct labels $x$ and $y$ used by the walks throughout the process.

Skipping $R_i$ means that we set $x_j^i=x_j^{i-1}$ and append the walk $P_i(x_j^{i-1})$ to $Q_j^{i-1}$ to obtain $Q_j^i$ for all $j\in[n]$, and set $H^i=H^{i-1}$.

Let us now focus on the rerouting case.
We set $x_k^i=x_k^{i-1}$ and append $P_i(x_k^{i-1})$ to $Q_k^{i-1}$ to obtain $Q_k^i$ for all $k\in[n]$ except one.
Let $j$ be the remaining index, let $x=x_j^{i-1}$, and let $y$ be the label of some unoccupied column.
We call the labels $x_1^{i-1},\ldots,x_n^{i-1},y$ \emph{active} on row $R_i$.
The rerouting that we are to describe, denoted by $x\to y$, can be performed if there are occurrences of $x$ and $y$ in $W_i$ with no occurrence of any other active label between them.
We set $x_j^i=y$ and take a connection between $P_i(x)$ and $P_i(y)$ as described above, with the other active labels forming the set $D$.
To obtain $Q_j^i$, we append to $Q_j^{i-1}$, in order, $P_i(x)$ up to the first vertex of the connection, the connection itself, and $P_i(y)$ from the last vertex of the connection to $p_i(y)$.
This way use neither the last three vertices of $P_i(x)$ for $i<h$ nor the first three vertices of $P_i(y)$ for $i>1$, because those vertices are at distance at least $6-3=3$ from $R_i$.

Furthermore, if $z=x_k^{i-1}$ for some $k\neq j$ and in $W_i$, between some occurrence of $z$ and the particular occurrence of $x$ used for the rerouting $x\to y$, there is no occurrece of any other active label, then we may add the edge $jk$ to $H^{i-1}$.
For the connecting set representing $jk$, we take a connection between $P_i(z)$ and $P_i(x)$ ending at the same vertex where the connected between $P_i(x)$ and $P_i(y)$ starts.
We let $H^i$ be the graph thus obtained, adding at most one edge on row $R_i$.
This particular choice for adding edges may seem arbitrary at this point, but it is precisely what we will use in the proof of Lemma~\ref{lem:routing}.

Let us verify that we indeed obtain a $3$-fat minor model of $H^i$ at each step $i$.
Parts of column sections used by different walks are at distance at least $5$ if they are on different columns and at least $6$ if their indices differ by at least $2$.
No two walks use the same section.
If two different walks use consecutive sections $P_r(x)$ and $P_{r+1}(x)$ of the same column, then the former walk leaves $P(x)$ on row $R_r$ and thus uses only $P_r'(x)$.
We have $d(P_r'(x),P_{r+1}(x))\geq 3$ by the definition of a configuration.
A connection on row $R_i$ is at distance at least $6-2=4$ from every other row $R_j$ and every column section with index $j\neq i$.
Since every vertex of a connection on $R_j$ is at distance at most $1$ from $R_j$ or belongs to a column section with index $j$, the two connections are at distance at least $6-1-1=4$ from each other.
Finally, each connection on row $R_i$ is at distance at least $3$ from the columns of all active labels other than the two used to define the connection.
This proves all required separations.

The process described above cannot always succeed.
For instance, if every $W_i$ is the same permutation of the labels (after compressing consecutive repetitions), then the order of the walks in the permutation never changes and we can add edges only between consecutive walks, which does not suffice when $n\geq 3$.
We will show that if the process fails, then we can find a large subset of $X$ with a certain ordering property, which will allow us to build a required fat minor or induced subdivision in a different way.

For $i\in[h]$ and a label $x\in X$, let ${\prec'_i}(x)$ be the ordering of $\set{y\in X\colon y\prec_i x}$ according to the \emph{last} occurrences in $W_i$ before the first occurrence of $x$.
For instance, if $W_i$ starts with $a,b,c,b,a,x$, then $a,b,c$ occur in this order in $\prec_i$ and in the order $c,b,a$ in ${\prec'_i}(x)$.

\begin{lemma}\label{lem:routing}
For all integers\/ $n,t\geq 1$, there is an integer\/ $m\geq 1$ such that for every integer\/ $c\geq 1$, there is an integer\/ $c'\geq 1$ such that the following holds.
Let\/ $A$ and\/ $Z$ be disjoint subsets of\/ $X$ with\/ $\size{A}=n$ and\/ $Z\subseteq V(G)$ such that\/ $d(P(x),P(y))\geq 5$ for all\/ $x\in A$ and\/ $y\in(A\cup Z)\setminus\set{x}$.
Let\/ $I\subseteq[h]$ with\/ $\size{I}\geq m$ be such that\/ $A\prec_i Z$ for all\/ $i\in I$.
Let\/ $\mu$ be a submeasure on\/ $G$ such that
\[
\mu(Z)\geq c'\qquad\text{and}\qquad
\mu(\set{y\in Z\colon d(P(x),P(y))\leq 4})\leq 1\quad\text{for every\/ }x\in Z\text{.}
\]
Then one of the following holds.
\begin{enumerate}
\item There is a\/ $3$-fat minor model of\/ $K_n$ in\/ $G$ rooted at\/ $\set{p_0(a)\colon a\in A}$ with all vertices belonging to\/ $S$, obtained by the routing process using only labels in\/ $A\cup Z$ and rerouting only on rows\/ $R_i$ with\/ $i\in I$.
\item There are a set\/ $Y\subseteq Z$ with\/ $\mu(Y)\geq c$ and a set\/ $I'\subseteq I$ with\/ $\size{I'}=t$ such that
\begin{itemize}
\item for any\/ $x,y\in Y$ with\/ $d(P(x),P(y))\geq 5$, the two labels\/ $x$ and\/ $y$ occur in the same order in\/ $\prec_i$ for all\/ $i\in I'$, and
\item the members of\/ $A$ occur in the same order in\/ ${\prec'_i}(x)$ for all\/ $i\in I'$ and\/ $x\in Y$.
\end{itemize}
\end{enumerate}
\end{lemma}

\begin{proof}
The first conclusion holds trivially for $n=1$, so assume $n\geq 2$.
Let
\[q=\binom n2{,}\qquad m=2(n!)^2(2n+t)q{,}\qquad c'=(n!)^m 2^{m+1}(c+2q+n){.}\]
We will use $q$ successive groups of $2n+t$ rows each.
On the rows of one group, we will interchange the walks occupying two consecutive columns of $A$ (in an appropriate ordering of $A$) and at the same time add the edge between the two vertices represented by these walks.

Choose an arbitrary set $I_0\subseteq I$ of size $m$.
For every $x\in Z$, consider the sequence of orderings of $A$ induced by ${\prec'_i}(x)$ for $i\in I_0$.
There are at most $(n!)^m$ such sequences.
Consequently, there is a set $Z'\subseteq Z$ with $\mu(Z')\geq 2^{m+1}(c+2q+n)$ such that for every $i\in I_0$, the ordering of $A$ induced by ${\prec'_i}(x)$ is the same for all $x\in Z'$.

Partition $Z'$ into two sets of measure at least $2^m(c+2q+n)$ each.
Applying the observation at the end of Section~\ref{sec:preliminaries} to the two sets successively in the orderings $\prec_i$ for $i\in I_0$, we obtain two subsets of measure at least $c+2q+n$ each such that in every one of these orderings all members of one subset precede all members of the other.
Thus we can denote the two subsets by $Y$ and $B$ so that $Y\prec_i B$ for all $i$ in some set $I_1\subseteq I_0$ with $\size{I_1}\geq m/2$.

Choose $n$ labels in $B$ one by one.
After choosing $x$, remove from both $B$ and $Y$ all labels $y$ with $d(P(x),P(y))\leq 4$.
By the assumption on $\mu$, each removal decreases the measure of either set by at most one.
In particular, we are left with $\mu(Y)\geq c+2q$.
For every $i\in I_1$, consider the ordering of the $n$ chosen labels induced by $\prec_i$ and the ordering of $A$ induced by ${\prec'_i}(x)$ for any $x\in Z'$.
There is a set $I_2\subseteq I_1$ of size $(2n+t)q$ on which both orderings are the same, as there are at most $(n!)^2$ pairs of orderings.
Let $b_1,\ldots,b_n$ be the chosen labels and $a_1,\ldots,a_n$ be the members of $A$, numbered so that for all $i\in I_2$,
\[A\prec_i Y\prec_i\set{b_1}\prec_i\cdots\prec_i\set{b_n}\]
and the members of $A$ occur in the order $a_n,\ldots,a_1$ in ${\prec'_i}(x)$ for all $x\in Z'$.

Partition $I_2$ into $q$ consecutive intervals of size $2n+t$ in the natural order of $I_2$.
Consider these intervals one by one.
If the orderings corresponding to the middle $t$ indices of the current interval agree on every pair of labels $x,y\in Y$ with $d(P(x),P(y))\geq 5$, then the second conclusion of the lemma holds for $Y$ and the set of these $t$ indices.
Otherwise, there are two of these indices $u<v$ and two labels $x,y\in Y$ with $d(P(x),P(y))\geq 5$ such that
\[y\prec_u x\qquad\text{and}\qquad x\prec_v y{.}\]
Fix such $u,v,x,y$ for the current interval and remove from $Y$ all labels $z$ with $d(P(z),P(x)\cup P(y))\leq 4$.
This decreases $\mu(Y)$ by at most $2$, so $\mu(Y)\geq c$ throughout the procedure.
Thus, unless the second conclusion holds, we have chosen $u,v,x,y$ for each of the $q$ intervals.
The columns of all distinct labels that we are going to use are at pairwise distance at least $5$.

We now carry out the routing process with the initial labels $a_1,\ldots,a_n$.
All rows for which no rerouting is specified are skipped.
The following observation justifies all the reroutings that we will perform.
Suppose that on row $R_i$ with $i\in I_2$, the label $a_j$ has the smallest index among the active labels in $A$, and $z$ is the first in $\prec_i$ among the active labels in $Z'$.
Between the last occurrence of $a_j$ before the first occurrence of $z$ and this occurrence of $z$, there is no occurrence of any other active label.
Indeed, for the labels in $A$ this follows from the ordering ${\prec'_i}(z)$, and for those in $Z'$ it follows from the choice of $z$.
Consequently, we can reroute $a_j\to z$ or $z\to a_j$, whichever of the two columns is occupied, provided the other is unoccupied.

Consider one of the $q$ intervals, with $u,v,x,y$ as chosen above.
Suppose that at the beginning of the interval the columns occupied by the walks are precisely those labeled by the members of $A$.
Fix $j\in[n-1]$.
We show how to interchange the walks occupying $P(a_j)$ and $P(a_{j+1})$ and add the edge between the vertices represented by these two walks (see Figure~\ref{fig:routing}).

On the first $j-1$ rows of the interval, perform the reroutings
\[a_r\to b_{n+1-r}\qquad\text{in increasing order of }r\in[j-1]{.}\]
At each step, $a_r$ has the smallest index among the active labels in $A$, and $b_{n+1-r}$ precedes all the other active labels among $b_1,\ldots,b_n$ in the ordering of the row in question.
Next, on the last row before the middle $t$ rows, on rows $R_u$ and $R_v$, and on the first row after the middle $t$ rows, respectively, perform the reroutings
\begin{equation}\label{eq:four-reroutings}
a_j\to x{,}\qquad a_{j+1}\to y{,}\qquad x\to a_{j+1}{,}\qquad y\to a_j{.}
\end{equation}
In the first and the last of these four reroutings, only one of $x$ and $y$ is active.
In the second, $y$ precedes $x$ in $\prec_u$, and in the third, $x$ precedes $y$ in $\prec_v$.
Both precede all the labels $b_1,\ldots,b_n$ in all the orderings under consideration.
Thus all four reroutings are possible by the observation above.

When performing the first rerouting in \eqref{eq:four-reroutings}, say on row $R_i$, we also add the desired edge.
Indeed, the last occurrence of $a_{j+1}$ before the first occurrence of $x$ precedes the last occurrence of $a_j$ before that $x$.
Between the former occurrence of $a_{j+1}$ and the latter occurrence of $a_j$ there is no occurrence of any other active label, by the ordering ${\prec'_i}(x)$ and the fact that $x$ precedes all the $b_k$ in $\prec_i$.
This is exactly what we require to add the edge.

\begin{figure}[t]
\centering
\begin{tikzpicture}[
  font=\small, line cap=round, line join=round, >=latex, yscale=-1,
  route/.style={line width=1.65pt,rounded corners=5pt},
  transfer/.style={route,black!55},
  first/.style={route,columnblue},
  second/.style={route,highlight},
  contact/.style={circle,draw=black!85,fill=white,line width=.9pt,inner sep=1.8pt},
]
\foreach \pos/\lab in {0/a_3,1.8/a_2,3.6/a_1,5.4/y,7.2/x,9/b_n}
  \node[below=4pt] at (\pos,.68) {$P(\lab)$};
\foreach \pos in {0,1.8,3.6,9}
  \draw[black!35,densely dashed] (\pos,.68) -- (\pos,-6.88);
\foreach \pos in {5.4,7.2}
  \draw[black!35,densely dashed] (\pos,.68) -- (\pos,-2.2) (\pos,-4) -- (\pos,-6.88);
\foreach \y in {0,-1.1,-2.2,-4,-5.1,-6.2}
  \draw[black!19,line width=.65pt] (-.55,\y) -- (9.55,\y);
\node[left] at (-.55,-2.2) {$R_u$};
\node[left] at (-.55,-4) {$R_v$};
\draw[transfer] (3.6,.68) -- (3.6,0) -- (9,0) -- (9,-6.2) -- (3.6,-6.2) -- (3.6,-6.88);
\draw[transfer,->] (5.9,0) -- (6.6,0);
\draw[transfer,->] (6.6,-6.2) -- (5.9,-6.2);
\draw[first] (1.8,.68) {[sharp corners] -- (1.8,-1.1)} -- (7.2,-1.1)
  {[sharp corners] -- (7.2,-2.4) .. controls (7.2,-2.85) and (5.4,-3.35) .. (5.4,-3.8)}
  -- (5.4,-4) -- (0,-4) -- (0,-6.88);
\draw[first,->] (3,-1.1) -- (3.85,-1.1);
\draw[first,->] (3.35,-4) -- (2.5,-4);
\draw[second,preaction={draw=white,line width=5.5pt}]
  (0,.68) -- (0,-2.2) -- (5.4,-2.2)
  {[sharp corners] -- (5.4,-2.4) .. controls (5.4,-2.85) and (7.2,-3.35) .. (7.2,-3.8)}
  -- (7.2,-5.1) -- (1.8,-5.1) -- (1.8,-6.88);
\draw[second,->] (3,-2.2) -- (3.85,-2.2);
\draw[second,->] (4.95,-5.1) -- (4.1,-5.1);
\foreach \pos/\col in {0/highlight,1.8/columnblue,3.6/black!55}
  \fill[\col] (\pos,.68) circle (2.2pt);
\foreach \pos/\col in {0/columnblue,1.8/highlight,3.6/black!55}
  \fill[\col] (\pos,-6.88) circle (2.2pt);
\draw[black!85,line width=1.65pt] (0,-1.1) node[contact] {} -- (1.8,-1.1) node[contact] {};
\foreach \y/\col/\src/\dest in {0/black!65/a_1/b_n,-1.1/columnblue/a_2/x,-2.2/highlight/a_3/y,
                                 -4/columnblue/x/a_3,-5.1/highlight/y/a_2,-6.2/black!65/b_n/a_1}
  \node[\col,anchor=west] at (9.85,\y) {$\src\to\dest$};
\node[anchor=west] at (12.1,-2.2) {$y\prec_u x$};
\node[anchor=west] at (12.1,-4) {$x\prec_v y$};
\end{tikzpicture}
\caption{One interchange in Lemma~\ref{lem:routing} with $j=2$, read from bottom to top.
The gray walk temporarily occupies $P(b_n)$ while the blue and orange walks exchange columns via $P(x)$ and $P(y)$, respectively.
The black segment between the open circles represents the new edge.
Between $R_u$ and $R_v$, the columns $P(x)$ and $P(y)$ switch the order of their first appearance while staying at distance at least $5$.
Skipped rows are omitted.}
\label{fig:routing}
\end{figure}
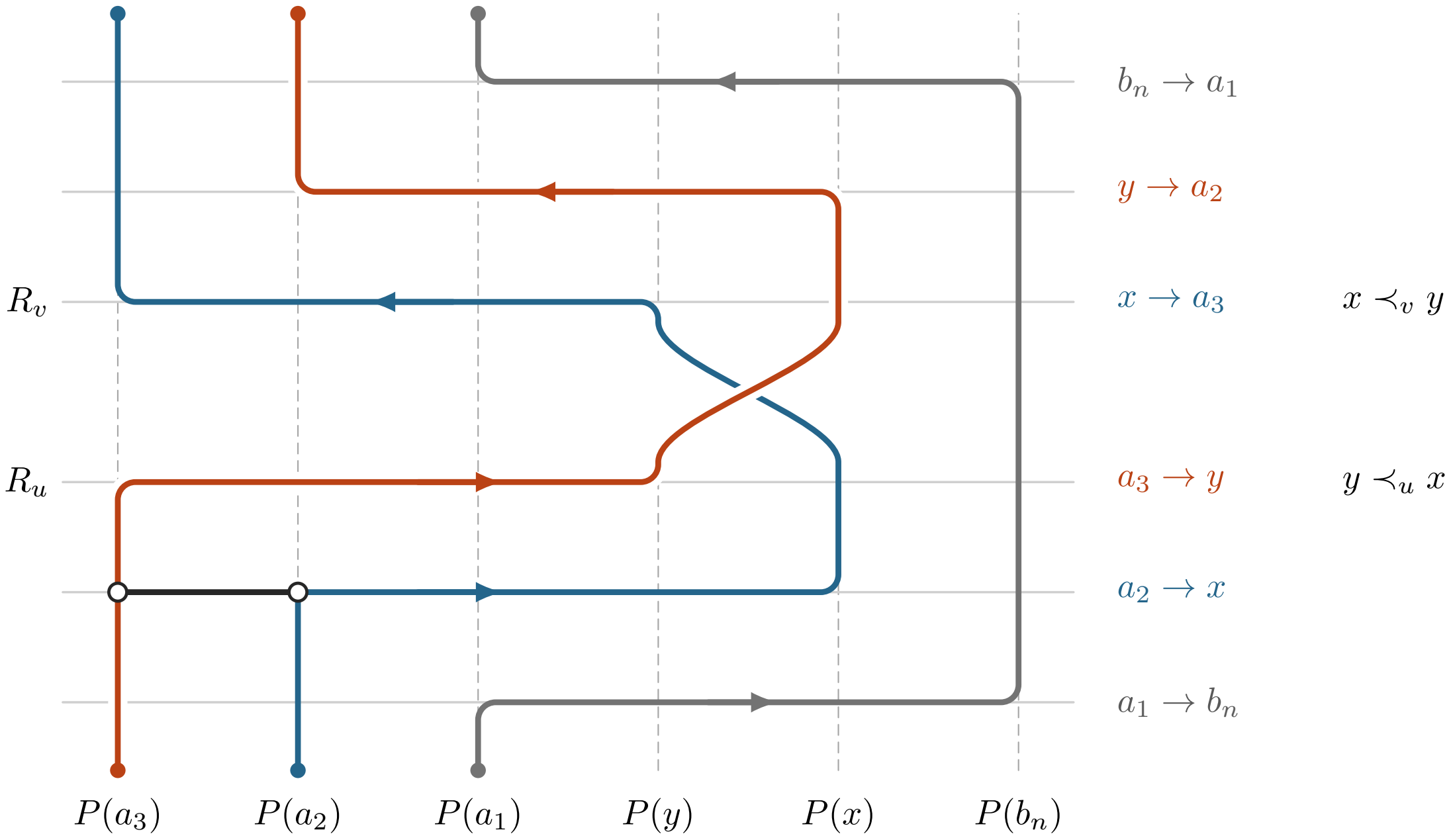

Finally, on the last $j-1$ rows of the interval, undo the first $j-1$ reroutings in reverse order, that is, perform
\[b_{n+1-r}\to a_r\qquad\text{in decreasing order of }r\in[j-1]{.}\]
Again, at each step the observation applies.
Thus the walk originally occupying $P(a_j)$ has gone via $P(x)$ to $P(a_{j+1})$, the one originally occupying $P(a_{j+1})$ has gone via $P(y)$ to $P(a_j)$, and all other walks occupy the same columns as at the beginning of the interval.

It remains to reverse the order of the walks occupying $P(a_1),\ldots,P(a_n)$ by $q$ interchanges of consecutive walks, using one interval for each interchange.
To this end, move the first walk to the last position by $n-1$ interchanges, then the new first walk to the penultimate position by $n-2$ interchanges, and so on.
Each pair of walks is interchanged exactly once.
Consequently, $H^h$ is the complete graph on $[n]$, which proves the first conclusion of the lemma.
\end{proof}

\section{Ordered matchings}
\label{sec:ordered-matchings}

Suppose that we obtain the second conclusion of Lemma~\ref{lem:routing}.
In both applications of the lemma, the vertices in $Y$ are the roots of their columns in the original configuration.
An edge of $G[Y]$ allows us to pass from one column to another at their roots without using a row.
We will need a matching in $G[Y]$ with a prescribed ordering of its vertices under $\prec_i$ for some $i\in I'$.
If the matching edges are sufficiently far apart, the bound on the lengths of the original columns ensures that $d(P(x),P(y))\geq 5$ whenever $x$ and $y$ are ends of distinct matching edges.
By the choice of $Y$ and $I'$, any two such ends then occur in the same relative order on all the selected rows.

An \emph{ordered matching} is a matching with a linear ordering of its vertices.
We assume that a matching has no isolated vertices.
Let $Y$ be a linearly ordered subset of the vertex set of a graph $G$.
A \emph{copy} of an ordered matching $M$ in $Y$ is an order-preserving injection of $V(M)$ into $Y$ mapping edges of $M$ to edges of $G$.
We identify such a copy with its vertex set.
For an integer $s\geq 1$, we say that the copy is \emph{$s$-distant} if any two distinct edges of the copy are at distance at least $s$ from each other in $G$, where we identify an edge with the set of its ends.

We use the following straightforward adaptation of a result of Briański, Davies, and Walczak~\cite{brianski-davies-walczak}, which they proved for induced ($2$-distant) copies and for $\radchi{2}$.

\begin{lemma}[Briański, Davies, and Walczak]\label{lem:ordered-matchings}
For every integer\/ $m\geq 1$, there is an integer\/ $b_m$ such that the following holds.
Let\/ $s\geq 1$ be an integer, let\/ $G$ be a graph, and let\/ $Y\subseteq V(G)$ be a set with\/ $\radchi{2s-1}(Y)>b_m$ endowed with a linear ordering.
Then there is an\/ $s$-distant copy of every ordered matching with\/ $m$ edges in\/ $Y$.
\end{lemma}

\begin{proof}
The idea is to remove either the leftmost or the rightmost vertex of the matching together with its neighbor, find a copy of the remaining matching by induction, and then insert the missing edge.
To make room for the neighbor in its prescribed position, we will require the intervals between consecutive vertices of the copy to have large measure.
Throughout the proof, by the measure of a set $U$ we mean $\radchi{2s-1}(U)$.

For $x,y\in Y$ with $x<y$, let $(x,y)=\set{z\in Y\colon x<z<y}$.
We say that a copy $X$ of an ordered matching in $Y$ is \emph{$r$-separated} if $\radchi{2s-1}((x,y))\geq r$ for any two vertices $x,y\in X$ with $x<y$.
Clearly, it suffices to impose this requirement on consecutive vertices of $X$.
When we consider copies in a subset of $Y$, we take the intervals in the ordering restricted to that subset.
All distances, however, are taken in $G$.

We prove by induction on $m$ that for every $r\geq 0$, there is an integer $f(m,r)$ such that if $Y$ does not contain an $r$-separated $s$-distant copy of some ordered matching $M$ with $m$ edges, then $\radchi{2s-1}(Y)\leq f(m,r)$.
The lemma will follow with $b_m=f(m,0)$.

For the base case $m=0$, we can take $f(0,r)=0$, since the empty matching has an \(r\)-separated \(s\)-distant copy in every ordered set.
Now, let $m\geq 1$, and suppose that $f(m-1,r')$ has been defined for every $r'\geq 0$.
Let
\[g(r')=2r'+f(m-1,r'){.}\]
For a copy $X$ of an ordered matching in an ordered set $U$, call the intervals between consecutive vertices of $X$ and the two intervals in $U$ before the first and after the last vertex of $X$ the \emph{gaps} of $X$ in $U$.
A copy of the empty matching has a single gap in $U$, namely $U$ itself.
If $\radchi{2s-1}(U)>g(r')$, then we can find in $U$ an $s$-distant copy of any ordered matching with $m-1$ edges such that every gap has measure at least $r'$.
Indeed, remove a prefix and a suffix of $U$ of measure $r'$ each and apply the induction hypothesis to the remaining set.
The prefix and the suffix are needed when the vertex to be inserted in the copy comes before its first or after its last vertex.

Let
\[c_1=g(2r+2m-1){,}\qquad c_2=g(2r+2c_1+1){,}\qquad f(m,r)=4g(c_2+2m-1){.}\]
Suppose that $Y$ does not contain an $r$-separated $s$-distant copy of $M$.
We may assume that $\radchi{2s-1}(Y)>2$, as otherwise we are done.
We may also assume that $G[Y]$ is connected, as otherwise we can restrict our attention to a connected component of $G[Y]$ of measure $\radchi{2s-1}(Y)$.

We define a layering $(A_0,\ldots,A_\ell)$ of $G[Y]$ as follows.
Let $A_0=\set{v}$, where $v$ is the leftmost vertex of $Y$.
Having already defined $A_0,\ldots,A_{i-1}$, consider the maximal intervals of $Y$ disjoint from $A_0\cup\cdots\cup A_{i-1}$.
Let $A_i$ be the set of all vertices that belong to one of these intervals and have a neighbor in $Y$ outside that interval.
Since $G[Y]$ is connected, this procedure terminates with all vertices included in the layers.

Observe that $(A_0,\ldots,A_\ell)$ is indeed a layering: if $x\in A_i$ and $y\in A_j$ are adjacent and $i<j$, then $y$ satisfies the condition for inclusion in $A_{i+1}$, so $j=i+1$.
In particular, layers of the same parity are pairwise anticomplete.
Consequently, considering the even and the odd layers separately, we obtain
\[\radchi{2s-1}(Y)\leq\radchi{2s-1}\Biggl(\,\bigcup_{i\text{ even}}A_i\Biggr)+\radchi{2s-1}\Biggl(\,\bigcup_{i\text{ odd}}A_i\Biggr)\leq 2\max_{0\leq i\leq\ell}\radchi{2s-1}(A_i){.}\]
Fix $i$ such that $\radchi{2s-1}(Y)\leq 2\radchi{2s-1}(A_i)$.
We have $i\geq 2$, as $A_0\cup A_1\subseteq N^1[v]$ and $\radchi{2s-1}(N^1[v])=1$.

\begin{claim}\label{clm:layer-intervals}
Let\/ $I_1,\ldots,I_t$ be the intervals considered when defining\/ $A_{i-1}$.
Then
\[\radchi{2s-1}(A_i)=\max_{j\in[t]}\radchi{2s-1}(A_i\cap I_j)\text{.}\]
\end{claim}

\begin{proof}[Proof of Claim~\ref{clm:layer-intervals}]
Let $x\in A_i\cap I_j$ and $y\in A_i\cap I_k$, where $j\neq k$.
If $x$ and $y$ were adjacent, then both would have been included in $A_{i-1}$.
Thus the sets $A_i\cap I_j$ for $j\in[t]$ are pairwise anticomplete, and the claim follows from \eqref{eq:anticomplete-measure}.
\renewcommand{\qedsymbol}{$\triangleleft$}
\end{proof}

Let $I$ be one of the intervals in Claim~\ref{clm:layer-intervals} such that $\radchi{2s-1}(A_i)=\radchi{2s-1}(A_i\cap I)$, and let $A=A_i\cap I$ and $B=A_{i-1}\cap I$.
The set $B$ splits $I$ into intervals $J_1,\ldots,J_p$, that is, the maximal intervals of $I$ disjoint from $B$.
Let $A_j'=A\cap J_j$ for $j\in[p]$.

\begin{claim}\label{clm:block-measure}
We have\/ $\radchi{2s-1}(A_j')\leq 2c_1$ for every\/ $j\in[p]$.
\end{claim}

\begin{proof}[Proof of Claim~\ref{clm:block-measure}]
Every vertex of $A_j'$ has a neighbor in $Y$ outside $J_j$.
Let $L$ and $R$ be the sets of vertices of $A_j'$ that have a neighbor in $Y$ to the left and to the right of $J_j$, respectively.
We show that $\radchi{2s-1}(L)\leq c_1$.
The proof that $\radchi{2s-1}(R)\leq c_1$ is symmetric, reversing the orderings of both $Y$ and $M$.
Since $A_j'=L\cup R$, this will prove the claim.

Suppose towards a contradiction that $\radchi{2s-1}(L)>c_1=g(2r+2m-1)$.
Let $x$ be the leftmost vertex of $M$, let $y$ be its neighbor, and let $M'$ be the ordered matching obtained from $M$ by removing $x$ and $y$.
By the induction hypothesis and the definition of $g$, there is an $s$-distant copy $X$ of $M'$ in $L$ such that every gap of $X$ in $L$ has measure at least $2r+2m-1$.
Consider the gap corresponding to the position of $y$ in the ordering of $M-x$.
Take a prefix and a suffix of this gap of measure $r$ each.
The remaining interval $U$ has measure at least $2m-1$.
Since $\size{X}=2m-2$ and $\radchi{2s-1}(N^s[z])\leq 1$ for every $z\in X$, there is a vertex
\[y'\in U\setminus\bigcup_{z\in X}N^s[z]{.}\]
As $y'\in L$, it has a neighbor $x'$ to the left of $J_j$.

We claim that $X\cup\set{x',y'}$ is an $r$-separated $s$-distant copy of $M$ in $Y$.
Indeed, $x'$ precedes all of $L$, and $y'$ occurs in the required gap.
The prefix and the suffix chosen in this gap and, if $y'$ does not precede all of $X$, the gap of $X$ before its first vertex show that the copy is $r$-separated.
Furthermore, if $x'$ or $y'$ were at distance less than $s$ from a vertex $z\in X$, we would have $y'\in N^s[z]$, contrary to the choice of $y'$.
This contradiction proves the claim.
\renewcommand{\qedsymbol}{$\triangleleft$}
\end{proof}

We call the non-empty sets $A_j'$ \emph{blocks}.
For each block except the last one, consider the first vertex of $B$ to its right.
We call the block \emph{left} if this vertex has a neighbor in $Y$ to the left of $I$, and \emph{right} otherwise, in which case it has a neighbor in $Y$ to the right of $I$ by the definition of $A_{i-1}$.
We call the last block right.
Observe that between any two left (right) blocks there is a vertex of $B$ that has a neighbor in $Y$ to the left (right) of $I$.
Let $\mathcal L$ and $\mathcal R$ be the unions of the left and the right blocks, respectively.

\begin{claim}\label{clm:left-right-measure}
We have\/ $\max(\radchi{2s-1}(\mathcal L),\radchi{2s-1}(\mathcal R))\leq g(c_2+2m-1)$.
\end{claim}

\begin{proof}[Proof of Claim~\ref{clm:left-right-measure}]
Again, let us focus on $\mathcal L$.
For $\mathcal R$, we reverse the orderings of $Y$ and $M$, keeping the blocks and using the observation above for any two right blocks.
Suppose towards a contradiction that $\radchi{2s-1}(\mathcal L)>g(c_2+2m-1)$.
Let $x,y,M'$ be as in the proof of Claim~\ref{clm:block-measure}.
We can find an $s$-distant copy $X'$ of $M'$ in $\mathcal L$ such that every gap of $X'$ in $\mathcal L$ has measure at least $c_2+2m-1$.
Let $U'$ be the gap corresponding to the position of $y$ and let
\[U''=U'\setminus\bigcup_{z\in X'}N^{2s-1}[z]{.}\]
Since $\size{X'}=2m-2$ and $\radchi{2s-1}(N^{2s-1}[z])=1$ for every $z\in X'$, we have
\[\radchi{2s-1}(U'')\geq c_2+2m-1-(2m-2)>c_2=g(2r+2c_1+1){.}\]
Consequently, we can find another $s$-distant copy $X''$ of $M'$ in $U''$ such that every gap of $X''$ in $U''$ has measure at least $2r+2c_1+1$.

As in the proof of Claim~\ref{clm:block-measure}, take a prefix and a suffix of measure $r$ each of the gap of $X''$ corresponding to the position of $y$.
The remaining interval has measure at least $2c_1+1$, so by Claim~\ref{clm:block-measure} it intersects at least two left blocks.
Thus, between two vertices of this interval there is a vertex $y'\in B$ having a neighbor $x'$ to the left of $I$.
In particular, $y'$ occurs in the required position with respect to both $X'$ and $X''$, and the same prefix and suffix provide the required intervals of measure at least $r$ in both cases.

It is quite possible that $y'$ is at distance less than $s$ from $X'$, as we have removed the balls $N^{2s-1}[z]$ only from a subset of $\mathcal L$.
Likewise, it is possible that $y'$ is at distance less than $s$ from $X''$.
However, the edge $x'y'$ cannot be at distance less than $s$ from both $X'$ and $X''$, as this would imply $d(X',X'')\leq (s-1)+1+(s-1)=2s-1$, contrary to the choice of $X''$.
Thus we can use $x',y'$ to extend one of $X',X''$ to an $r$-separated $s$-distant copy of $M$, a contradiction.
\renewcommand{\qedsymbol}{$\triangleleft$}
\end{proof}

Since $\mathcal L\cup\mathcal R=A$, Claims \ref{clm:layer-intervals} and~\ref{clm:left-right-measure} imply
\[\radchi{2s-1}(Y)\leq 2\radchi{2s-1}(A_i)=2\radchi{2s-1}(A)\leq 2\bigl(\radchi{2s-1}(\mathcal L)+\radchi{2s-1}(\mathcal R)\bigr)\leq 4g(c_2+2m-1)=f(m,r){,}\]
which completes the proof.
\end{proof}

\section{Proof of Theorem~\ref{thm:coarse-hadwiger}}
\label{sec:coarse-hadwiger}

The following observation explains the choice of $R$ in the proofs of Theorems~\ref{thm:coarse-hadwiger} and~\ref{thm:scott-seymour}.
Let $\rho$ and $\sigma$ be as in Lemma~\ref{lem:configuration} for a given height $h$, and let
\begin{equation}\label{eq:scale-constants}
s=2\rho+5{,}\qquad R=\max(\sigma,2s-1){.}
\end{equation}
In a $\rho$-bounded $X$-rooted configuration, for any $x,y\in X$, we have
\begin{equation}\label{eq:column-separation}
d(x,y)\geq s\quad\Longrightarrow\quad d(P(x),P(y))\geq 5{.}
\end{equation}
Let $\mu$ be a submeasure on $G$ such that $\mu(N^R[v])\leq 1$ for every $v\in V(G)$.
Then for every $Z\subseteq X$ and $x\in Z$, the set of all $y\in Z$ with $d(P(x),P(y))\leq 4$ is contained in $N^{s-1}[x]$ and thus has measure at most $1$, as required in Lemma~\ref{lem:routing}.
This remains true if we replace the columns by parts of the columns, keeping their labels.
Furthermore, if $\mu$ is maxing, then $\mu(Y)\leq\radchi{R}(Y)\leq\radchi{2s-1}(Y)$ for every $Y\subseteq V(G)$.
Indeed, in a coloring witnessing the definition of $\radchi{R}(Y)$, each monochromatic component has measure at most $1$, so by \eqref{eq:anticomplete-measure} the same holds for each color class.

\begin{proof}[Proof of Theorem~\ref{thm:coarse-hadwiger}]
By Lemma~\ref{lem:fat-minor-powers}, it suffices to find positive integers $R$ and $C$ depending only on $H$ such that every graph $G$ with $\radchi{R}(G)>C$ contains $H$ as a $3$-fat minor.
This will give $c_H=C-1$.

Let $n=\max(2,\size{V(H)})$ and $m=\binom n2$.
Let $c=b_m+1$, where $b_m$ is the constant claimed by Lemma~\ref{lem:ordered-matchings}.
Let $m'$ and $c'$ be the constants claimed by Lemma~\ref{lem:routing} for $n$, $t=n$, and $c$.
Let $h=2m'$, let $\rho$ and $\sigma$ be the constants claimed by Lemma~\ref{lem:configuration} for $h$, and let $s$ and $R$ be as in \eqref{eq:scale-constants}.
Finally, let
\[C=2^h\cdot 2^{h+1}(c'+n){.}\]
Let $G$ be a graph with $\radchi{R}(G)>C$.
We will find a $3$-fat minor model of $K_n$ in $G$.
We apply Lemma~\ref{lem:configuration} with $\mu=\radchi{R}$, obtaining a $\rho$-bounded $X$-rooted configuration of height $h$ with $\radchi{R}(X)>2^{h+1}(c'+n)$.
Let $W_i$, $\prec_i$, and ${\prec'_i}(x)$ be defined as in Section~\ref{sec:routing}.

Partition $X$ into two sets of measure at least $2^h(c'+n)$ each.
Applying the observation at the end of Section~\ref{sec:preliminaries} to the two sets in each of the $h$ orderings $\prec_i$, we obtain two sets $U$ and $Z$ of measure at least $c'+n$ each such that $U\prec_i Z$ for at least $h/2=m'$ indices $i\in[h]$, possibly exchanging the roles of the two sets.
Choose $n$ vertices in $U$ one by one, removing $N^{s-1}[x]$ from $U$ and $Z$ after each choice of a vertex $x$.
Let $A$ be the set of chosen vertices.
We are left with $\radchi{R}(Z)\geq c'$, and by \eqref{eq:column-separation}, the columns with labels in $A$ are at distance at least $5$ from one another and from $P(Z)$.

We apply Lemma~\ref{lem:routing}.
If the first conclusion holds, then we have the desired $3$-fat minor model of $K_n$ in $G$.
Thus suppose that the second conclusion holds, and let $Y\subseteq Z$ and $I'=\set{i_1,\ldots,i_n}$ with $i_1<\cdots<i_n$ be as in this conclusion.

Consider the ordered matching with $m$ edges whose vertices form $n$ consecutive groups of size $n-1$ each, with exactly one edge joining each pair of groups.
Specifically, let the $j$th group consist of the pairs
\[(j,1),\ldots,(j,j-1),(j,j+1),\ldots,(j,n)\]
in this order, and let $(j,k)$ and $(k,j)$ be adjacent for all distinct $j,k\in[n]$.
Since $\radchi{2s-1}(Y)\geq\radchi{R}(Y)\geq c>b_m$, by Lemma~\ref{lem:ordered-matchings}, there is an $s$-distant copy of this ordered matching in $Y$ with the ordering $\prec_{i_1}$.
Let $x_{jk}$ be the vertex of $Y$ corresponding to $(j,k)$.
Thus $x_{jk}x_{kj}\in E(G)$, and by \eqref{eq:column-separation}, the columns of the ends of different matching edges are at distance at least $5$ from one another.

We use row $R_{i_j}$ to connect the columns with labels in the $j$th group.
For every $j\in[n]$, take the initial part of the walk traversing $R_{i_j}$ up to and including the first visit by which all the labels $x_{jk}$ with $k\neq j$ have been written down.
For each such $k$, add to it a path of length at most $2$ from the vertex at which $x_{jk}$ was first written down to $P_{i_j}(x_{jk})$.
Let $B_j$ be the connected set thus obtained.
For all $1\leq j<k\leq n$, let
\[B_{jk}=\bigcup_{i=1}^{i_j}P_i(x_{jk})\ \cup\ \bigcup_{i=1}^{i_k}P_i(x_{kj}){.}\]
The set $B_{jk}$ is connected, as the two parts of the union contain the ends of the edge $x_{jk}x_{kj}$.
It intersects both $B_j$ and $B_k$.
Figure~\ref{fig:ordered-matching} shows the ordered matching and the resulting minor model.

\begin{figure}[t]
\centering
\begin{tikzpicture}[
  font=\small, line cap=round, line join=round, yscale=-1,
  branch/.style={black!85, line width=1.6pt},
  connector/.style={columnblue, line width=1pt},
  matching edge/.style={preaction={draw=white, line width=4pt}},
  contact/.style={circle, draw, fill=white, line width=.9pt, inner sep=1.65pt},
]
\foreach \j in {1,...,4} {
  \pgfmathsetmacro{\rowheight}{-1.3-(\j-1)*1.05}
  \pgfmathsetmacro{\groupstart}{3.5*(\j-1)}
  \draw[branch] (-.85,\rowheight) node[left] {$R_{i_{\j}}$}
    -- (\groupstart+1.6,\rowheight) node[right=6pt] {$B_{\j}$};
}
\foreach \j/\k in {1/2,2/3,3/4,1/3,2/4,1/4} {
  \ifnum\j\k=14
    \tikzset{connector/.append style={highlight,line width=1.6pt}}
  \fi
  \foreach \a/\b in {\j/\k,\k/\j} {
    \pgfmathsetmacro{\pos}{3.5*(\a-1)+.9*(\b-1-(\b>\a))}
    \pgfmathsetmacro{\rowheight}{-1.3-(\a-1)*1.05}
    \coordinate (x\a\b) at (\pos,0);
    \draw[branch] (\pos-.2,\rowheight) -- ++(.2,.32);
    \draw[connector] (x\a\b) -- (\pos,\rowheight+.32) node[contact] {} -- ++(0,-.16);
    \node[connector,fill=white,inner sep=1.5pt] at (\pos,-.37) {$x_{\a\b}$};
  }
  \pgfmathsetmacro{\radius}{(2.6*(\k-\j)+.9)/2}
  \pgfmathsetmacro{\height}{.85*(\k-\j)+.25}
  \draw[connector,matching edge] (x\j\k)
    arc[start angle=180,end angle=0,x radius=\radius cm,y radius=\height cm];
  \ifnum\j\k=14
    \path (x\j\k) ++(\radius,\height) node[highlight,above] {$B_{14}$};
  \fi
  \fill[connector] (x\j\k) circle (2pt) (x\k\j) circle (2pt);
}
\end{tikzpicture}
\caption{The ordered matching and the resulting $3$-fat minor model of $K_4$.
The roots are shown in the order $\prec_{i_1}$.
Each branch set $B_j$ follows $R_{i_j}$ and reaches the three columns of its group at the open circles.
The edge $x_{14}x_{41}$ joins the two highlighted column prefixes forming $B_{14}$.}
\label{fig:ordered-matching}
\end{figure}
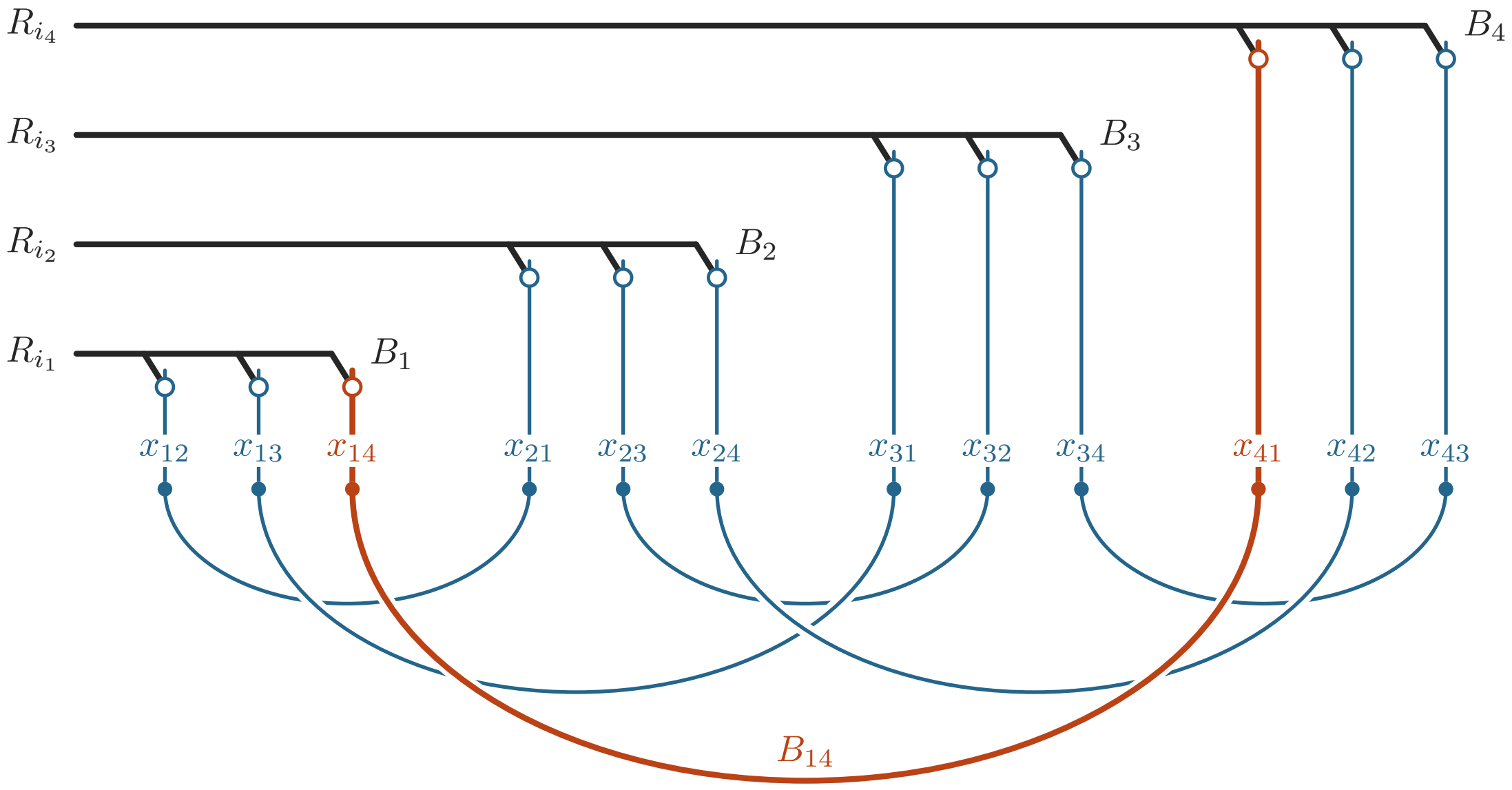

We claim that the sets $B_j$ and $B_{jk}$ are the branch sets and the connecting sets, respectively, of a $3$-fat minor model of $K_n$ in $G$.
Indeed, distinct branch sets are at distance at least $3$ from each other by the same argument as for connections on different rows in Section~\ref{sec:routing}, and distinct connecting sets are at distance at least $5$ from each other.
It remains to show that for pairwise distinct $j,k,\ell\in[n]$,
\[d\biggl(B_j,\bigcup_{i=1}^{i_k}P_i(x_{k\ell})\biggr)\geq 3{.}\]
If $k<j$, then $i_k<i_j$, and this follows immediately from the separation of $R_{i_j}$ from the column sections with indices different from $i_j$.
Suppose $k>j$.
For every $a\neq j$, we have $x_{ja}\prec_{i_1}x_{k\ell}$, and since $x_{ja}$ and $x_{k\ell}$ belong to different matching edges, we also have $x_{ja}\prec_{i_j}x_{k\ell}$ by the choice of $Y$ and $I'$.
Moreover, $x_{k\ell}$ cannot be written down at the same visit as any $x_{ja}$, as their columns are at distance at least $5$.
Consequently, the entire initial part of the walk used for $B_j$ stays at distance at least $3$ from $P(x_{k\ell})$, and so do the paths added to it.
This proves the claim.
Note that we did not need the two ends of any matching edge to occur in the same order in the orderings $\prec_{i_1},\ldots,\prec_{i_n}$.

We have thus proved that every graph $G$ with $\radchi{R}(G)>C$ contains $K_n$ and therefore also $H$ as a $3$-fat minor.
\end{proof}

\section{Star subdivisions}
\label{sec:star-subdivisions}

In the proof of Theorem~\ref{thm:coarse-hadwiger}, we have used walks through columns, rows, and vertices connecting them as branch sets of a fat minor model, with connecting sets attached to multiple places along the walks.
In a subdivision of a graph $H$, we need a single vertex to represent each vertex $v$ of $H$, with $\deg_H(v)$ paths starting at it.
We first show how to find such a vertex together with initial parts of the paths.

A \emph{star subdivision} with center $v$ and leaves $z_1,\ldots,z_a$ comprises paths $Q_1,\ldots,Q_a$ of positive length from $v$ to $z_1,\ldots,z_a$, respectively, pairwise disjoint except for $v$.
We call the paths \emph{arms} of the star subdivision.
The star subdivision is \emph{induced} in $G$ if the paths are induced in $G$ and the sets $Q_1\setminus\set{v},\ldots,Q_a\setminus\set{v}$ are pairwise anticomplete in $G$.

We use the following lemma of Scott and Seymour \cite[2.2]{scott-seymour-vi}, which itself is an extension of \cite[Lemma~5]{scott}.
We include the proof for completeness.
This is the only place in the proof of Theorem~\ref{thm:scott-seymour} where we make use of a bound on the clique number.

\begin{lemma}[Scott and Seymour]\label{lem:shallow-star}
For all integers\/ $a\geq 2$, $\ell\geq 0$, and\/ $\kappa\geq 1$, there is an integer\/ $M$ such that the following holds.
Let\/ $G$ be a graph with\/ $\omega(G)\leq\kappa$, let\/ $v\in V(G)$, and let\/ $Z\subseteq N^\ell[v]$ with\/ $\size{Z}\geq M$.
Then there is an induced star subdivision in\/ $G$ with\/ $a$ leaves in\/ $Z$ and all arms of length at most\/ $\ell$.
\end{lemma}

\begin{proof}
We will use the following observation here and in the proof of the next lemma.
If a directed graph has maximum outdegree at most $d$, then its underlying undirected graph has average degree at most $2d$, and therefore it has a vertex of degree at most $2d$. 

We proceed by induction on $\ell$.
For $\ell=0$, we can take $M=2$, and the assumptions are vacuous.
Now, let $\ell\geq 1$, and let $M'$ be the constant claimed by the induction hypothesis for $a$, $\ell-1$, and $\kappa$.
By Ramsey's theorem, there is an integer $b$ such that every graph on $b$ vertices contains a clique of size $\kappa+1$ or an independent set of size $a$.
Let
\[d=(\ell+1)(M'-1){,}\qquad M=(2d+1)b{.}\]
We can assume that $\size{N^{\ell-1}[x]\cap Z}\leq M'-1$ for every vertex $x$ of $G$, as otherwise the conclusion follows from the induction hypothesis.

For every $z\in Z$, let $Q_z$ be a shortest path from $v$ to $z$ in $G$.
Consider the directed graph on $Z$ in which there is an edge from $z$ to $z'$ if $z\neq z'$ and $d(Q_z,z')\leq\ell-1$.
Since $\size{N^{\ell-1}[x]\cap Z}\leq M'-1$ for each of the at most $\ell+1$ vertices $x$ of $Q_z$, the maximum outdegree of this directed graph is at most $d$.
Thus, by the observation above, there is a set $Z'\subseteq Z$ with $\size{Z'}=b$ such that $d(Q_z,z')\geq\ell$ for all distinct $z,z'\in Z'$.

Since $v$ belongs to all the paths $Q_z$ with $z\in Z'$, each of them has length exactly $\ell$.
Any two of them have only $v$ in common, as any other common vertex would be at distance at most $\ell-1$ from their ends in $Z'$.
Furthermore, if two vertices different from $v$ on two different paths are adjacent, then both are neighbors of $v$.
Indeed, if one of them is the $j$th vertex after $v$ on $Q_z$ with $j\geq 2$, then the other is at distance at most $1+\ell-j\leq\ell-1$ from $z$.
By the choice of $b$ and the assumption that $\omega(G)\leq\kappa$, some $a$ of the first vertices after $v$ on the paths are pairwise non-adjacent.
The corresponding paths form the required induced star subdivision.
\end{proof}

Consider a $\rho$-bounded $X$-rooted configuration of height $2k$ in $G$.
For every $x\in X$, let
\[
P^-(x)=P_1(x)\cup\cdots\cup P_k(x){,}\qquad
P^+(x)=P_{k+1}(x)\cup\cdots\cup P_{2k}(x).
\]
We call $P^-(x)$ and $P^+(x)$ the \emph{lower half} and the \emph{upper half} of the column $P(x)$, respectively.
They have the vertex $p_k(x)$ in common.
For $U\subseteq X$ and $\varepsilon\in\set{-,+}$, let $P^\varepsilon(U)=\bigcup_{x\in U}P^\varepsilon(x)$, and let $-\varepsilon$ denote the sign opposite to $\varepsilon$.

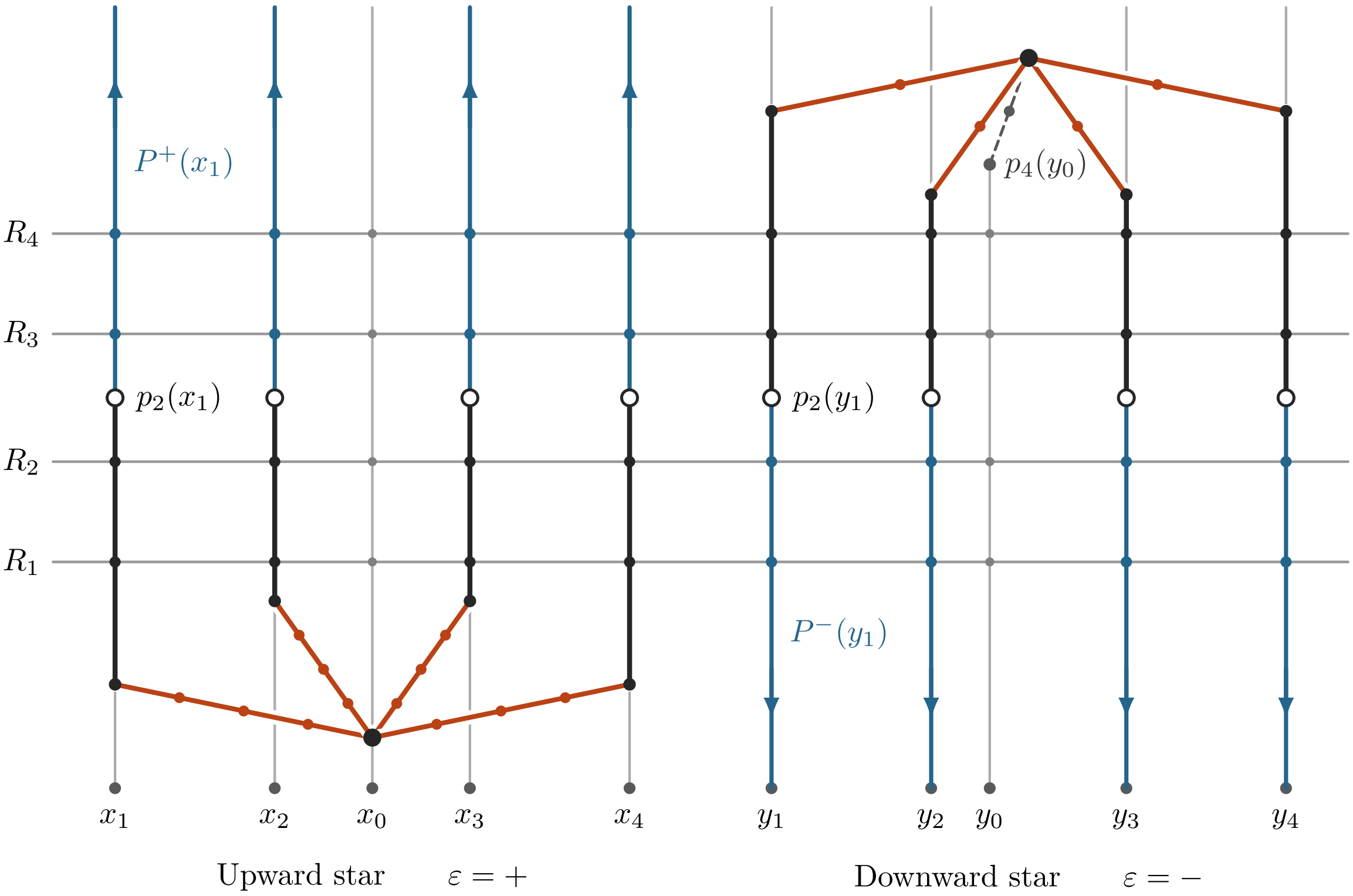
\begin{figure}[t]
\centering
\begin{tikzpicture}[
  font=\small, line cap=round, line join=round, >=latex,
  row/.style={black!40,line width=.85pt},
  column/.style={black!33,line width=.8pt},
  arm/.style={black!85,line width=1.6pt},
  link/.style={highlight,line width=1.55pt,preaction={draw=white,line width=4.5pt}},
  extension/.style={columnblue,line width=1.35pt},
  leaf/.style={circle,draw=black!85,fill=white,line width=.95pt,inner sep=1.8pt},
]
\foreach \i/\level in {1/-1.85,2/-.72,3/.72,4/1.85}
  \draw[row] (-.7,\level) node[black,left] {$R_{\i}$} -- (13.9,\level);
\foreach \shift/\dir/\lab in {2.9/1/x,10.3/-1/y} {
  \begin{scope}[xshift=\shift cm]
    \ifnum\dir=1
      \def\auxpos{0}
      \def\auxend{4.4}
    \else
      \def\auxpos{-.44}
      \def\auxend{2.63}
      \draw[black!65,densely dashed,line width=.95pt] (\auxpos,\auxend) -- (0,3.83);
      \fill[black!65] (-.22,3.23) circle (1.75pt);
      \node[black!80,right=1pt] at (\auxpos,\auxend) {$p_4(y_0)$};
    \fi
    \foreach \i/\pos/\top in {1/-2.9/4.4,2/-1.1/4.4,0/\auxpos/\auxend,3/1.1/4.4,4/2.9/4.4} {
      \draw[column] (\pos,-4.4) -- (\pos,\top);
      \foreach \level in {-1.85,-.72,.72,1.85}
        \fill[black!50] (\pos,\level) circle (1.45pt);
      \node[below=3pt] at (\pos,-4.4) {$\lab_{\i}$};
      \fill[black!65] (\pos,-4.4) circle (1.9pt);
    }
    \ifnum\dir=-1
      \fill[black!65] (\auxpos,\auxend) circle (2pt);
    \fi
    \begin{scope}[yscale=\dir]
      \coordinate (center) at (0,-3.83);
      \foreach \pos/\level in {-2.9/-3.23,-1.1/-2.29,1.1/-2.29,2.9/-3.23} {
        \draw[link] (center) -- (\pos,\level);
        \ifnum\dir=1
          \foreach \t in {.25,.5,.75}
            \path (center) -- (\pos,\level) node[pos=\t,circle,fill=highlight,inner sep=0pt,minimum size=3.5pt] {};
        \else
          \path (center) -- (\pos,\level) node[midway,circle,fill=highlight,inner sep=0pt,minimum size=3.5pt] {};
        \fi
        \draw[arm] (\pos,\level) -- (\pos,0);
        \fill[black!85] (\pos,\level) circle (2pt) (\pos,-.72) circle (1.8pt) (\pos,-1.85) circle (1.8pt);
        \draw[extension] (\pos,0) -- (\pos,4.4);
        \draw[extension,->] (\pos,3.05) -- (\pos,3.62);
        \fill[columnblue] (\pos,.72) circle (1.8pt) (\pos,1.85) circle (1.8pt);
        \node[leaf] at (\pos,0) {};
      }
      \fill[black!85] (center) circle (2.9pt);
      \node[right=3pt] at (-2.9,0) {$p_2(\lab_1)$};
    \end{scope}
    \ifnum\dir=1
      \node[columnblue,right=2pt] at (-2.9,2.65) {$P^+(x_1)$};
      \node at (0,-5.4) {Upward star\qquad $\varepsilon=+$};
    \else
      \node[columnblue,right=2pt] at (-2.9,-2.65) {$P^-(y_1)$};
      \node at (0,-5.4) {Downward star\qquad $\varepsilon=-$};
    \fi
  \end{scope}
}
\end{tikzpicture}
\caption{The two alternatives in Lemma~\ref{lem:half-column-star} illustrated on one configuration with $k=2$ and all ten labels in $U$.
On the left, the center lies on $P^-(x_0)$.
On the right, the center is two steps from the nearest column.
The dashed path from $p_4(y_0)$ to the center is common to four paths of length $4$ joining $P^+(y_0)$ to $P^+(y_1),\ldots,P^+(y_4)$.
Each arm starts in orange and then follows a column in black to a leaf marked by an open circle.
The blue arrows indicate how to extend the arms.}
\label{fig:half-column-stars}
\end{figure}

We would like to construct an induced star subdivision in the lower half of the configuration with leaves $p_k(x)$ for some labels $x$, so that we can extend the arms along the upper halves of the respective columns.
To this end, we need these upper halves to be far apart from one another.
It may happen, however, that the lower halves of many columns are far apart from one another while the upper halves of the same columns all intersect one of them.
In such a case, we can easily join the respective vertices $p_k(x)$ by short paths in the upper half of the configuration, which suggests that we should try to construct the star subdivision there and extend its arms in the lower half.
The following lemma shows that one of these two approaches always works.
Figure~\ref{fig:half-column-stars} illustrates both possibilities.

\begin{lemma}\label{lem:half-column-star}
Let\/ $a\geq 2$, $\rho,\kappa\geq 1$, and\/ $\ell=4\rho+9$.
There is an integer\/ $K$ such that the following holds.
Let\/ $G$ be a graph with $\omega(G)\leq\kappa$ and with a configuration as above, and let\/ $\mu$ be a maxing submeasure on\/ $G$ such that\/ $\mu(N^{2\rho+4}[v])\leq 1$ for every\/ $v\in V(G)$.
Let\/ $U\subseteq X$ with\/ $\mu(U)>K$.
Then there are a sign\/ $\varepsilon\in\set{-,+}$, distinct labels\/ $x_1,\ldots,x_a\in U$, and an induced star subdivision in\/ $G$ with arms\/ $Q_1,\ldots,Q_a$ of length at most\/ $\ell$ ending at\/ $p_k(x_1),\ldots,p_k(x_a)$, respectively, such that
\begin{enumerate}
\item $Q_1\cup\cdots\cup Q_a\subseteq N^2[P^{-\varepsilon}(U)]$,
\item $d(P^\varepsilon(x_i),P^\varepsilon(x_j))\geq 5$ for all distinct\/ $i,j\in[a]$,
\item $d(Q_i,P^\varepsilon(x_j))\geq 3$ for all distinct\/ $i,j\in[a]$.
\end{enumerate}
\end{lemma}

\begin{proof}
The first part of the proof follows an argument of Scott~\cite[proof of Lemma 6, (10)--(17)]{scott}.
Let $b=(2\ell+3)a$, let $M$ be the constant claimed by Lemma~\ref{lem:shallow-star} for $b$, $\ell$, and $\kappa$, and let $K=M^2$.
For $\delta\in\set{-,+}$, let $J^\delta$ be the graph with vertex set $U$ in which two distinct vertices $x$ and $y$ are adjacent if and only if $d_G(P^\delta(x),P^\delta(y))\leq 4$.

Let $S$ be a maximal independent set in $J^-$.
Partition $U$ into sets $U_x$ for $x\in S$ so that $x\in U_x\subseteq N_{J^-}[x]$ for every $x\in S$.
Since $P^-(y)\subseteq N^\rho_G[y]$ for all $y\in U$, we have $U_x\subseteq N_G^{2\rho+4}[x]$ and thus $\mu(U_x)\leq 1$ for all $x\in S$.
Let $F$ be the graph with vertex set $S$ in which two distinct vertices $x$ and $y$ are adjacent if and only if there is an edge of $G$ between $U_x$ and $U_y$.
For every non-empty independent set $S'$ of $F$, we have
\[\mu\biggl(\bigcup_{x\in S'}U_x\biggr)=\max_{x\in S'}\mu(U_x)\leq 1{.}\]
Consequently, $\chi(F)\geq\mu(U)>M^2$, so there is a vertex $v\in S$ with degree at least $M^2$ in $F$.
Let $T$ be a set of $M^2$ neighbors in $F$.

For every $x\in T$, there is an edge $yz$ of $G$ with $y\in U_v$ and $z\in U_x$.
Since $y\in P^-(y)$ and $z\in P^-(z)$, we have $yz\in E(J^-)$.
Thus $d_{J^-}(v,x)\leq 3$ for all $x\in T$.
Recall also that $T$ is an independent set in $J^-$.
We consider two cases.

If some $w\in T$ has at least $M$ neighbors in $J^+[T]$, let $T'$ be a set of $M$ such neighbors and let $\varepsilon=-$.
For every $x\in T'$, we can join $p_k(w)$ to $p_k(x)$ by a walk of length at most $2\rho+4$ contained in $N^2[P^+(U)]$.
Indeed, we can use a path of length at most $4$ joining $P^+(w)$ to $P^+(x)$ and parts of the two column walks.
Every vertex of the joining path is at distance at most $2$ from one of its ends.

Otherwise, since $\size{T}=M^2$, $J^+[T]$ contains an independent set $T'$ of size $M$.
Let $\varepsilon=+$.
For every $x\in T'$, we can join $p_k(v)$ to $p_k(x)$ by a walk of length at most $4\rho+9$ contained in $N^2[P^-(U)]$.
Indeed, take the path $v,y,z,x$ in $J^-$ obtained above.
For each edge of this path, join the lower halves of the corresponding columns by a path of length at most $4$ in $G$, using the edge $yz$ itself for $y$ and $z$.
These at most three paths of total length at most $4+1+4=9$ together with parts of at most four column walks give the required walk.

In either case, $T'$ is independent in $J^\varepsilon$, so the sets $P^\varepsilon(x)$ for $x\in T'$ are at pairwise distance at least $5$.
In particular, the vertices $p_k(x)$ for $x\in T'$ are distinct.
In the subgraph of $G$ induced by the union of the walks constructed above, they are all at distance at most $\ell$ from the same vertex.
Applying Lemma~\ref{lem:shallow-star} to this induced subgraph, we obtain an induced star subdivision with $b$ arms of length at most $\ell$ ending at $p_k(x_1),\ldots,p_k(x_b)$ for some distinct $x_1,\ldots,x_b\in T'$.
Let $Q_1,\ldots,Q_b$ be the respective arms.

Consider the directed graph on $[b]$ in which there is an edge from $i$ to $j$ if $i\neq j$ and $d_G(Q_i,P^\varepsilon(x_j))\leq 2$.
Since the sets $P^\varepsilon(x_j)$ are at pairwise distance at least $5$, each vertex of $Q_i$ is at distance at most $2$ from at most one of them.
Thus the maximum outdegree of this directed graph is at most $\ell+1$.
By the observation in the proof of Lemma~\ref{lem:shallow-star}, its underlying undirected graph has an independent set of size at least $b/(2\ell+3)=a$.
Keeping the arms corresponding to $a$ members of this independent set, we obtain the required star subdivision.
\end{proof}

\section{Proof of Theorem~\ref{thm:scott-seymour}}
\label{sec:scott-seymour}

We need to choose a set $U$ to which we will apply Lemma~\ref{lem:half-column-star} several times, and a set $Z$ to which we will apply Lemma~\ref{lem:routing}.
The labels of the leaves of the star subdivisions obtained from Lemma~\ref{lem:half-column-star} will form the set $A$ in Lemma~\ref{lem:routing}.
Thus we would like to have $U\prec_i Z$ for many indices $i$ in the half of the configuration in which we will extend the arms.
The difficulty is that we do not know which half this will be until we have chosen $U$.
This is the reason for considering three sets in the following lemma.

\begin{lemma}\label{lem:tripartition}
Let\/ $m,c\geq 1$, let\/ $I^-$ and\/ $I^+$ be disjoint sets of size\/ $6m$ each, and let\/ $\prec_i$ for\/ $i\in I^-\cup I^+$ be linear orderings of a set\/ $X\subseteq V(G)$.
Let\/ $\mu$ be a submeasure on\/ $G$ such that\/ $\mu(\set{x})\leq 1$ for every\/ $x\in X$ and\/ $\mu(X)\geq 3\cdot 2^{36m}c$.
Then there are three pairwise disjoint subsets of\/ $X$ of measure at least\/ $c$ each, one of them denoted by\/ $U$, such that for each\/ $\varepsilon\in\set{-,+}$, one of the other two sets, denoted by\/ $Z^\varepsilon$, satisfies\/ $U\prec_i Z^\varepsilon$ for at least\/ $m$ indices\/ $i\in I^\varepsilon$.
The sets\/ $Z^-$ and\/ $Z^+$ may coincide.
\end{lemma}

\begin{proof}
Partition $X$ into three sets of measure at least $2^{36m}c$ each.
Apply the observation at the end of Section~\ref{sec:preliminaries} to every pair of the sets in each of the $12m$ orderings, replacing the sets by the subsets thus obtained.
After these $36m$ applications, each set has measure at least $c$, and each ordering of $X$ induces an ordering of the three sets in which every member of an earlier set precedes every member of a later set.

For each $\varepsilon\in\set{-,+}$, there are $m$ indices in $I^\varepsilon$ for which the ordering of the three sets is the same, as there are only six possible orderings.
Take for $U$ a set that is last in neither of the two orderings thus obtained, and for $Z^-$ and $Z^+$ any sets following $U$ in the respective orderings.
\end{proof}

\begin{proof}[Proof of Theorem~\ref{thm:scott-seymour}]
We can assume that $H$ has at least one edge.
Indeed, adding a component consisting of a single edge to $H$ can only enlarge the class of graphs that exclude induced subdivisions of $H$.
Let
\[p=\size{V(H)}{,}\qquad q=\size{E(H)}{,}\qquad n=2q{,}\qquad a=\max(2,\Delta(H)){.}\]
We will construct a star subdivision for every vertex $v$ of $H$ and use a distinct arm of this star subdivision for every edge of $H$ incident with $v$.
Thus we will use $n$ arms altogether.

Let $c=b_q+1$, where $b_q$ is the constant claimed by Lemma~\ref{lem:ordered-matchings}, and let $m$ and $c'$ be the constants claimed by Lemma~\ref{lem:routing} for $n$, $t=n$, and $c$.
Let $k=6m$ and $h=2k$.
Let $\rho$ and $\sigma$ be the constants claimed by Lemma~\ref{lem:configuration} for $h$, and let $s$ and $R$ be as in \eqref{eq:scale-constants}.
We prove that $\radchi{R}(G)$ is bounded in terms of $\omega(G)$ for graphs $G$ that exclude induced subdivisions of $H$.
Note that all constants defined so far depend only on $H$.

Let $\kappa\geq 1$, let $\ell=4\rho+9$, and let $K$ be the constant claimed by Lemma~\ref{lem:half-column-star} for $a$, $\rho$, and $\kappa$.
Let
\[D=1+a\ell+a{,}\qquad b=(2p-1)D+\max(K+1,c'){,}\qquad C(\kappa)=2^h\cdot 3\cdot 2^{36m}b{.}\]
We show that if $G$ is a graph with $\omega(G)\leq\kappa$ and $\mu$ is a maxing submeasure on $G$ such that
\[\mu(N^R[v])\leq 1\quad\text{for all }v\in V(G)\qquad\text{and}\qquad\mu(V(G))>C(\kappa){,}\]
then $G$ contains an induced subdivision of $H$.

Apply Lemma~\ref{lem:configuration}, obtaining a $\rho$-bounded $X$-rooted configuration of height $2k$ in $G$ with $\mu(X)>3\cdot 2^{36m}b$.
We use the notation from Sections~\ref{sec:routing} and~\ref{sec:star-subdivisions} for this configuration.
Let
\[I^-=\set{1,\ldots,k}{,}\qquad I^+=\set{k+1,\ldots,2k}{.}\]
Apply Lemma~\ref{lem:tripartition} to the orderings $\prec_i$ for $i\in I^-\cup I^+$ with $b$ in place of $c$.
Let $U,Z^-,Z^+$ be the sets thus obtained.

We apply Lemma~\ref{lem:half-column-star} to $U$ successively $2p-1$ times.
After each application, for every vertex $w$ of the star subdivision obtained and for each of the $a$ labels $w$ chosen in that application, we remove $N^{s-1}[w]$ from $U$, $Z^-$, and $Z^+$.
As the star subdivision has at most $1+a\ell$ vertices, this decreases the measure of each of the three sets by at most $D$.
Consequently, throughout the procedure, $\mu(U)>K$ and $\mu(Z^-),\mu(Z^+)\geq c'$.

Consider two of these applications of Lemma~\ref{lem:half-column-star}.
Every vertex of the earlier star subdivision or of a column with one of its chosen labels is at distance at most $\rho$ from a vertex $w$ used for a removal after this application.
Every vertex of the later star subdivision or of a column with one of its chosen labels is at distance at most $\rho+2$ from some vertex of $U$ that survived the removal.
Thus the two star subdivisions together with their respective columns are at distance at least $s-\rho-(\rho+2)=3$ from each other.
For the columns alone, we obtain the bound $s-2\rho=5$ by \eqref{eq:column-separation}.
The same reasoning shows that every star subdivision together with its columns is at distance at least $5$ from $P(Z^-\cup Z^+)$.

At least $p$ applications of Lemma~\ref{lem:half-column-star} give the same sign $\varepsilon$.
Choose $p$ of the corresponding star subdivisions and assign them bijectively to the vertices of $H$.
For every $v\in V(H)$, let $u_v$ be the center of the star subdivision assigned to $v$.
Keep $\deg_H(v)$ arms of this star subdivision, one for each edge $e$ incident with $v$, and denote the respective arms and labels by $Q_{v,e}$ and $a_{v,e}$.
Thus $Q_{v,e}$ joins $u_v$ to $p_k(a_{v,e})$.
For an isolated vertex $v$, we keep just $u_v$.
Let
\[A=\set{a_{v,e}\colon e\in E(H),\ v\in e}{,}\qquad Z=Z^\varepsilon{.}\]
We identify an edge of $H$ with the set of its ends.
We have $\size{A}=n$, $\mu(Z)\geq c'$, and $A\prec_i Z$ for all $i$ in some set $I\subseteq I^\varepsilon$ of size $m$.
By Lemma~\ref{lem:half-column-star} and the separations established above, the sets $P^\varepsilon(x)$ for $x\in A$ are at distance at least $5$ from one another and from $P(Z)$.

We now show how to connect the leaves of the star subdivisions according to the pairing of $A$ given by the edges of $H$.
Let
\[
S'=P(Z)\enspace\cup\enspace
\bigcup_{i\in I^\varepsilon}N[R_i]\enspace\cup\enspace
\bigcup_{i\in I^\varepsilon\setminus\set{k,k+1}}P_i(A){.}
\]
We claim that $S'$ is at distance at least $3$ from each of the star subdivisions we have kept.
Indeed, each such star subdivision is contained in $N^2[P^{-\varepsilon}(X)]$.
The indices of the sections forming $P^{-\varepsilon}(X)$ differ from every index in $I^\varepsilon$ and by at least $2$ from every index in $I^\varepsilon\setminus\set{k,k+1}$.
Consequently, each such star subdivision is at distance at least $6-2-1=3$ from every $N[R_i]$ with $i\in I^\varepsilon$ and at least $6-2=4$ from every $P_i(A)$ with $i\in I^\varepsilon\setminus\set{k,k+1}$.
It is also at distance at least $5$ from $P(Z)$, which proves the claim.

We will find, for every edge $e=vw$ of $H$, a connected set $F_e$ such that
\begin{equation}\label{eq:edge-set}
\set{p_k(a_{v,e}),p_k(a_{w,e})}\subseteq F_e\subseteq P^\varepsilon(a_{v,e})\cup P^\varepsilon(a_{w,e})\cup S'{,}
\end{equation}
and such that $d(F_e,F_{e'})\geq 3$ for all distinct $e,e'\in E(H)$.

To this end, consider the following $(A\cup Z)$-labeled configuration of height $m$.
Keep only the rows $R_i$ with $i\in I$, numbering them $R_{i_1},\ldots,R_{i_m}$ in increasing order of the indices if $\varepsilon=+$ and in decreasing order if $\varepsilon=-$.
For every $x\in A\cup Z$, start the new column at $p_k(x)$ and follow $P^\varepsilon(x)$ in the order of the rows just specified, stopping at the end of the section corresponding to the last row kept.
More precisely, let $j_0=k$ and, for $r\in[m]$, let $j_r=i_r$ if $\varepsilon=+$ and $j_r=i_r-1$ if $\varepsilon=-$.
The $r$th section of the new column is the part of the column walk from $p_{j_{r-1}}(x)$ to $p_{j_r}(x)$ obtained by concatenating the sections with indices
\[\min(j_{r-1},j_r)<i\leq\max(j_{r-1},j_r)\]
in increasing order if $\varepsilon=+$ and in decreasing order, reversing each walk, if $\varepsilon=-$.
Each new section comprises precisely one section corresponding to a row kept.
The sections forming two non-consecutive new sections have indices differing by at least $2$.
For two consecutive new sections, the only constituent sections whose indices differ by less than $2$ are the last of the former and the first of the latter.
Thus the last condition in the definition of a configuration follows from the same condition for these two constituent sections and the separation by at least $6$ for all other pairs.
Reversing the walks simply interchanges the two inequalities in this condition.
The word of the $r$th row can be taken to be $W_{i_r}$ restricted to $A\cup Z$, as only $P_{i_r}(x)$ can come within distance $2$ of $R_{i_r}$.
In particular, the orderings of the labels on the rows have not changed.

We apply Lemma~\ref{lem:routing} to this configuration with the set of all $m$ row indices.
The bound on $\mu$ required for each $x\in Z$ follows from the observation after \eqref{eq:column-separation}, since each new column is part of the original column with the same label.
Suppose first that we obtain a $3$-fat minor model of $K_n$ rooted at $\set{p_k(x)\colon x\in A}$ by the routing process.
For $e=vw\in E(H)$, let $F_e$ be the union of the two branch sets rooted at $p_k(a_{v,e})$ and $p_k(a_{w,e})$ and the connecting set representing the edge between them.
Clearly, the sets $F_e$ are connected and at pairwise distance at least $3$.
To see \eqref{eq:edge-set}, observe that all internal vertices of the connections used in the routing process belong to $S'$, while their ends belong to the column sections used by the respective walks.
All sections of the new columns belong to $S'$ except possibly the first sections of the columns with labels in $A$.
Each of the latter sections is used only by the walk starting at its root, as initially all the columns with labels in $A$ are occupied.
This proves \eqref{eq:edge-set}.

Now, suppose that the second conclusion of Lemma~\ref{lem:routing} holds.
Let $Y\subseteq Z$ with $\mu(Y)\geq c$ be the set and let $R_{h_1},\ldots,R_{h_n}$ be the rows obtained in this conclusion, where $h_1,\ldots,h_n$ occur in this order in the sequence $i_1,\ldots,i_m$.
Number the members of $A$ as $a_1,\ldots,a_n$ so that they occur in the order $a_n,\ldots,a_1$ in ${\prec'_{h_j}}(y)$ for every $j\in[n]$ and $y\in Y$.
We will follow the column of $a_j$ from $p_k(a_j)$ to row $R_{h_j}$ and use this row to get to the column of some $y_j\in Y$, which we will then follow all the way down to $y_j$.
To see how to choose $y_1,\ldots,y_n$, consider the parts of the columns that we will use for each $j\in[n]$.
Let
\[
A_j=\begin{cases}
P_{k+1}(a_j)\cup\cdots\cup P_{h_j}(a_j)&\text{if }\varepsilon=+{,}\\
P_k(a_j)\cup\cdots\cup P_{h_j}(a_j)&\text{if }\varepsilon=-{,}
\end{cases}
\qquad
Y_j=P_1(y_j)\cup\cdots\cup P_{h_j}(y_j){,}
\]
where in the second case the indices in the definition of $A_j$ decrease from $k$ to $h_j$.

For each $e=vw\in E(H)$, match the indices of $a_{v,e}$ and $a_{w,e}$ in the sequence $a_1,\ldots,a_n$.
Consider indices $j$ and $j'$ belonging to different edges of this matching.
The set $A_{j'}$ contains a section of index $h_j$ exactly when $j'>j$.
Since we always follow $P(y_{j'})$ down to its root, $Y_{j'}$ contains such a section exactly when $h_{j'}>h_j$.
For $\varepsilon=+$ these two inequalities are equivalent, and for $\varepsilon=-$ the latter is equivalent to $j'<j$.
Thus, whenever $h_j<h_{j'}$, we want $y_j\prec_{h_j}y_{j'}$ so that we can reach $Y_j$ along $R_{h_j}$ while avoiding $Y_{j'}$.

We therefore order $[n]$ by \emph{increasing} $h_j$, irrespective of the sign $\varepsilon$.
Since $\radchi{2s-1}(Y)\geq\mu(Y)>b_q$ by the observation following \eqref{eq:column-separation}, Lemma~\ref{lem:ordered-matchings} applied to $Y$ with the ordering $\prec_{h_1}$ gives an $s$-distant copy of this ordered matching.
Let $y_j$ be the vertex of the copy corresponding to $j$.
Thus
\begin{equation}\label{eq:matching-order}
y_j\prec_{h_1}y_{j'}\quad\text{if and only if}\quad h_j<h_{j'}{,}
\end{equation}
and $y_jy_{j'}\in E(G)$ whenever $j$ and $j'$ are matched.
In particular, for $\varepsilon=-$ we have $y_n\prec_{h_1}\cdots\prec_{h_1}y_1$.
Figure~\ref{fig:star-matching} shows how the matching connects the stars in both cases.

Consider the part of $W_{h_j}$ from the last occurrence of $a_j$ before the first occurrence of $y_j$ to this occurrence of $y_j$.
We claim that this part of the word contains
\begin{itemize}
\item no occurrence of $a_{j'}$ for any $j'>j$, and
\item no occurrence of $y_{j'}$ for any $j'$ with $h_{j'}>h_j$ such that $j'$ is not matched with $j$.
\end{itemize}
The first assertion follows from the ordering of $A$ in ${\prec'_{h_j}}(y_j)$.
For the second, observe that $y_j$ and $y_{j'}$ belong to different matching edges, so $d(y_j,y_{j'})\geq s$.
By \eqref{eq:column-separation}, their columns, and therefore also the parts of these columns in the new configuration, are at distance at least $5$.
Consequently, by \eqref{eq:matching-order} and the second conclusion of Lemma~\ref{lem:routing}, we have $y_j\prec_{h_j}y_{j'}$, as required.

\begin{figure}[p]
\centering
\begin{tikzpicture}[
  font=\small, line cap=round, line join=round,
  arm/.style={black!85, line width=1.6pt},
  route/.style={columnblue, line width=1pt},
  selected/.style={highlight, line width=1.6pt},
  leaf/.style={circle, draw, fill=white, line width=.9pt, inner sep=1.65pt},
  label on path/.style={fill=white, inner sep=1.4pt},
]
\foreach \direction/\shift/\bottom in {1/0/-1.1,-1/-6.1/-6.14} {
  \begin{scope}[yshift=\shift cm]
  \foreach \j in {1,...,8}
    \coordinate (a\j) at ({.9*(8-\j)},0);
  \foreach \vertex/\first/\last in {v/8/6,w/5/4,z/3/2,t/1/1} {
    \coordinate (center) at ({.9*(8-(\first+\last)/2)},{-.88*\direction});
    \foreach \j in {\first,...,\last}
      \draw[arm] (center) -- (a\j);
    \fill[arm] (center) circle (2.5pt);
    \path (center) ++(0,{-.32*\direction}) node {$u_{\vertex}$};
  }
  \foreach \j in {1,...,8} {
    \pgfmathsetmacro{\rowheight}{\direction*(.97+.60*(\j-1))}
    \pgfmathsetmacro{\rootpos}{11.25+.9*\direction*(\j-4.5)}
    \coordinate (y\j) at (\rootpos,\bottom);
    \ifnum\j=3 \tikzset{route/.style=selected}\fi
    \ifnum\j=8 \tikzset{route/.style=selected}\fi
    \draw[route,rounded corners=3pt] (a\j) |- (\rootpos,\rowheight) -- (y\j);
    \node[route,label on path] at (7.2,\rowheight) {$L_{\j}$};
    \path (a\j) ++(0,{.38*\direction}) node[route,label on path] {$a_{\j}$};
    \node[route,leaf] at (a\j) {};
    \path (y\j) ++(0,.35) node[route,label on path] {$y_{\j}$};
  }
  \foreach \j/\mate in {4/6,2/5,1/7,3/8} {
    \ifnum\j=3 \tikzset{route/.style=selected}\fi
    \pgfmathsetmacro{\radius}{.45*(\mate-\j)}
    \pgfmathsetmacro{\height}{.26*(\mate-\j)+.22}
    \draw[route,preaction={draw=white,line width=4pt}]
      (y\j) arc[start angle={90+90*\direction},end angle={90+270*\direction},
                x radius=\radius cm,y radius=\height cm];
    \fill[route] (y\j) circle (2pt) (y\mate) circle (2pt);
  }
  \ifnum\direction=1
    \node at (7.2,\bottom-2.48) {(a) Upward stars\qquad $\varepsilon=+$,\quad $k<h_1<\cdots<h_8$};
  \else
    \node at (7.2,\bottom-2.48) {(b) Downward stars\qquad $\varepsilon=-$,\quad $k\geq h_1>\cdots>h_8$};
  \fi
  \end{scope}
}
\end{tikzpicture}
\caption{Connecting the stars by an ordered matching in the proof of Theorem~\ref{thm:scott-seymour}.
The open circles are the leaves $p_k(a_j)$, and the filled circles on the right are the roots $y_j$ in increasing order of $h_j$.
Each $L_j$ joins $A_j$ on the left to $Y_j$ on the right.
The highlighted set $F_e$ for $e=vz$ follows $A_8,L_8,Y_8$, crosses the edge $y_8y_3$, and returns along $Y_3,L_3,A_3$.}
\label{fig:star-matching}
\end{figure}

As in Section~\ref{sec:routing}, we obtain a connection $L_j$ between $P_{h_j}(a_j)$ and $P_{h_j}(y_j)$ with all internal vertices in $N[R_{h_j}]$ and at distance at least $3$ from the sections of index $h_j$ of all columns with labels listed above.
Indeed, in the new configuration, each of these columns is at distance at least $5$ from both columns to be joined.
We do not need to avoid the column of $y_{j'}$ when $j'$ is matched with $j$.

For every edge $e$ of $H$ corresponding to a matched pair $j,j'$, let
\[F_e=A_j\cup L_j\cup Y_j\cup Y_{j'}\cup L_{j'}\cup A_{j'}{.}\]
This set is connected, as $y_jy_{j'}$ is an edge of $G$, and it satisfies \eqref{eq:edge-set}.
Column sections used for different edges of $H$ are at distance at least $5$ from each other.
The connections are at pairwise distance at least $3$, and each $L_j$ is at distance at least $4$ from all column sections of index different from $h_j$.
Every section of index $h_j$ used for another edge of $H$ is among those we have taken care to avoid in the construction of $L_j$.
Thus $d(F_e,F_{e'})\geq 3$ for all distinct $e,e'\in E(H)$.

It remains to join the sets $F_e$ with the respective arms of the star subdivisions.
For every $e=vw\in E(H)$, let
\[T_e=Q_{v,e}\cup F_e\cup Q_{w,e}{.}\]
By \eqref{eq:edge-set}, the set $T_e$ is connected and contains $u_v$ and $u_w$.
Since $S'$ is at distance at least $3$ from every star subdivision kept, \eqref{eq:edge-set} implies that the only parts of $F_e$ that can intersect or have neighbors in any of the star subdivisions are contained in $P^\varepsilon(a_{v,e})$ and $P^\varepsilon(a_{w,e})$.
By Lemma~\ref{lem:half-column-star} and the separation between different star subdivisions together with their columns, the former set is at distance at least $3$ from all the centers and all the arms except $Q_{v,e}$, and the latter satisfies the analogous property for $Q_{w,e}$.
This includes $u_v$ and $u_w$ since each center belongs to at least two arms of the original star subdivision, even if we kept only one.
Since the star subdivisions are induced and the sets $F_e$ are at pairwise distance at least $3$, it follows that the sets $T_e\setminus\set{u_v,u_w}$ for $e=vw\in E(H)$ are pairwise disjoint and anticomplete to one another, and each of them is disjoint from and anticomplete to all centers other than $u_v$ and $u_w$.

For every $e=vw\in E(H)$, take a shortest path from $u_v$ to $u_w$ in $G[T_e]$.
Each such path is induced, and by the above, their union together with the vertices $u_v$ for isolated vertices $v$ of $H$ induces a subdivision of $H$ in $G$.

Finally, let $G$ be a non-empty graph that excludes induced subdivisions of $H$.
Since $\radchi{R}$ is a maxing submeasure on $G$ with $\radchi{R}(N^R[v])=1$ for every vertex $v$ of $G$, we can apply what we have just proved with $\mu=\radchi{R}$ and $\kappa=\omega(G)$ to obtain
\[\radchi{R}(G)\leq C(\omega(G)){.}\]
Since $R$ depends only on $H$, this proves Theorem~\ref{thm:scott-seymour} with $f(0)=0$ and $f(\kappa)=C(\kappa)$ for $\kappa\geq 1$.
\end{proof}

\section*{Statement on AI use}

The proofs of Theorems \ref{thm:coarse-hadwiger} and~\ref{thm:scott-seymour} were found by ChatGPT-6.3 Astra in the course of the following interaction with the author.
The model failed when asked directly to find a proof of Theorem~\ref{thm:coarse-hadwiger}.
The model was then asked to prove, for subcubic graphs $H$, the Scott--Seymour conjecture: the class of graphs excluding induced subdivisions of $H$ is $\rho$-controlled for some $\rho$.
The model produced a purported proof, which the author did not examine at this stage.
The model was then asked to prove the Scott--Seymour conjecture for general graphs $H$, and it failed.
Next, the model was asked to extend the argument proposed for subcubic graphs $H$ to obtain weak diameter colorings with a bounded number of colors on $H$-induced-minor-free graphs, and it succeeded.
The model was then asked to prove Theorem~\ref{thm:coarse-hadwiger}, and it succeeded again.
In these proofs, the model used a custom buffered breadth-first search and established, as an auxiliary result, a variant of Lemma~\ref{lem:ordered-matchings} for the ordered matching in which all edges cross.
The model was asked to simplify the arguments by using Lemmas \ref{lem:configuration} and~\ref{lem:ordered-matchings}, which resulted in the proof presented in this paper.

Next, the model was asked to modify the proof of the Scott--Seymour conjecture for subcubic graphs $H$ to match closely the approach from the proof of Theorem~\ref{thm:coarse-hadwiger}.
Finally, the model was asked to generalize the proof thus obtained to all graphs $H$, in which it succeeded, providing the proof presented in this paper.

ChatGPT-5.6 Astra produced the first draft of the paper.
The author supplied an outline, several of his earlier papers as examples of his style of presentation, and the proof from \cite{brianski-davies-walczak}, which the proof of Lemma~\ref{lem:ordered-matchings} is an adaptation of.
The author subsequently revised the draft, both directly and with the assistance of Codex.
The actual statement of Theorem~\ref{thm:scott-seymour} came out of this process.
Codex was also used to produce the figures and to check the mathematical arguments.
The author has verified all proofs presented in this paper and takes full responsibility for its mathematical content.

\end{document}